\documentclass[10pt,reqno]{amsart}
\usepackage{palatino}
\usepackage[margin=2.4cm]{geometry}
\usepackage{amsmath,amssymb,amsfonts,amstext,verbatim,amsthm,mathrsfs,enumerate}
\usepackage[all]{xy}
\usepackage[mathcal]{eucal}
\usepackage{microtype}
\usepackage[new]{old-arrows}
\usepackage{tikz-cd}
\usepackage{extpfeil}

\usepackage[
colorlinks=true,
linkcolor=blue,
citecolor=red,
urlcolor=blue, pagebackref=true]{hyperref}

\hypersetup{colorlinks,linkcolor={blue},citecolor={red},urlcolor={blue}}
\renewcommand*{\backref}[1]{}
\renewcommand*{\backrefalt}[4]{[{%
		\ifcase #1 Not cited.%
		\or $\uparrow$~#2.%
		\else $\uparrow$~#2.%
		\fi%
	}]}

\def\makeCal#1{
	\expandafter\newcommand\csname c#1\endcsname{\mathcal{#1}}
}
\def\makeBB#1{
	\expandafter\newcommand\csname b#1\endcsname{\mathbb{#1}}
}
\def\makeFrak#1{
	\expandafter\newcommand\csname f#1\endcsname{\mathfrak{#1}}
}

\newtheorem{theorem}{Theorem}[section]
\newtheorem{proposition}[theorem]{Proposition}
\newtheorem{lemma}[theorem]{Lemma}

\newtheorem{remark}[theorem]{Remark}

\theoremstyle{definition}
\newtheorem{definition}[theorem]{Definition}
\newtheorem{example}[theorem]{Example}

\theoremstyle{plain}
\newtheorem*{Question*}{Question}
\theoremstyle{plain}
\newtheorem*{Definition*}{Definition}
\newcommand {\id}{\operatorname{id}}
\newcommand{\im}{\operatorname{im}}
\newcommand{\coker}{\operatorname{coker}}

\renewcommand{\Im}{\operatorname{Im}}

\newcommand{\Tor}{\operatorname{tor}}
\newcommand{\res}{\operatorname{res}}
\newcommand{\Res}{\operatorname{Res}}

\newcommand{\isom}{\cong}

\newcommand{\ses}{short exact sequence }
\newcommand{\les}{long exact sequence }

\numberwithin{equation}{section}

\newcommand{\mc}[1]{\mathcal{#1}}

\usepackage{marvosym} % For Email/Letter icons. 
\renewcommand{\email}[2][1]{\thanks{\textit{Email address}#1: \href{mailto:#2}{#2}}}

\renewcommand{\address}[2][1]{\thanks{\textit{Address}#1: #2}} 

\newcommand\fnnum[1]{\textsuperscript{#1}}
\makeatother

\begin{document}
	
	\title[Parabolic Lie algebroid connections in higher dimensions]{Parabolic Lie algebroid connections in higher dimensions}
	
	\author[S. Chakraborty]{Sujoy Chakraborty}
	\address[\fnnum{1}]{Department of Mathematics,
		Indian Institute of Science Education and Research Tirupati,
		Andhra Pradesh 517507, India}
	\email[\fnnum{1}]{sujoy.cmi@gmail.com, sujoychakraborty@labs.iisertirupati.ac.in}

	\author[J. Pine]{Jagadish Pine}
	
	\address[\fnnum{2}]{Indian Institute of Science Education and Research, Pune,   Dr Homi Bhabha Rd, Pashan, Maharashtra 411008}
	
	\email[\fnnum{2}]{math.jagadishpine@gmail.com, jagadish.pine@iiserpune.ac.in}
	
	\date{}
	
	
	
	\begin{abstract}
		Let $X$ be a smooth projective variety over an algebraically closed field $k$ of characteristic zero. Given a Lie algebroid $(V,\phi)$ on $X$, we define the notion of (quasi-)parabolic $(V,\phi)$--connections on a parabolic vector bundle on $X$, generalizing the earlier definition when $X$ is a curve. Using the Lie algebroid $(V,\phi)$, we  construct analogues of Atiyah sequences on a parabolic vector bundle $E_*$ on $X$, and link its splitting to the existence of a (quasi-)parabolic $(V,\phi)$--connection on $E_*$. We also give a sufficient condition for the existence of a parabolic $(V,\phi)$-connection on $E_*$ when $\dim X\ge 3$. 
	\end{abstract}
	
	\maketitle
	\begin{footnotesize}
		\tableofcontents
	\end{footnotesize}
	
	\section{Introduction}
	Let $X$ be a smooth connected projective variety over an algebraically closed
	field $k$ of characteristic zero. A Lie algebroid on $X$ is a vector bundle
	(i.e. a locally free sheaf of finite rank) $V$ on $X$, equipped with a Lie
	algebra structure together with an $\mc O_X$-linear morphism $\phi: V\to T_X$, called the anchor map, which intertwines
	the Lie algebra structure with the Lie bracket operation on the tangent bundle $T_X$. Given a Lie algebroid $(V,\phi)$ on $X$, one can extend the notion of
	usual connections on a vector bundle $E$ to what is known as Lie algebroid
	connections, also called $(V,\phi)$--connections, on $E$. In a
	$(V,\phi)$--connection, $V$ replaces the role of $T_X$, and the anchor map $\phi$
	is used to describe the Leibniz rule; see Definition
	\ref{def:lie-algebroid-connection}. By suitably choosing the Lie algebroid
	$(V,\phi)$, a wide class of differential and algebro-geometric structures can be
	simultaneously generalized as particular instances of $(V,\phi)$--connections --
	examples include (twisted) Higgs bundles \cite{H87, N91, S92}, flat connections
	\cite{S92}, logarithmic connections \cite{Del}, foliations \cite{PP18}, and
	Simpson's $\Lambda$-modules \cite{S94, T12}.
	
	The notion of parabolic vector bundles over a curve was introduced by Mehta and Seshadri \cite{MS80}, and was later extended to higher dimensional varieties by Maruyama and Yokogawa \cite{MY92,Yok95}. Several other authors, including Mochizuki \cite{M06}, have given different descriptions of parabolic sheaves in higher dimensions. However, under some additional conditions (for example, when the parabolic sheaf is locally abelian, meaning it is locally a direct sum of parabolic line bundles in the sense of \cite[Lemma 2.1]{IS07derham}), these definitions usually coincide. Locally free parabolic sheaves in the sense of \cite[Definition 3.1]{Yok95} agrees with the notion of locally abelian parabolic sheaves. Parabolic bundles can also be interpreted in several different ways. When the weights are rational, they correspond to orbifold bundles \cite{Bis97} and to
	vector bundles on root stacks \cite{Bor07, BorLaa23}.  They arise naturally from logarithmic flat
	connections and their Deligne extensions \cite{Del, IS07derham}, and from tame
	harmonic bundles via the Kobayashi--Hitchin correspondence \cite{M06}.
	The appropriate notion of connections on parabolic vector bundles is the notion of parabolic connections -- these are logarithmic connections on the underlying vector bundle which satisfy certain additional conditions on the residues along the parabolic divisor.
	
	So far, $(V,\phi)$--connections on parabolic bundles have been studied mainly over curves \cite{ABKS26}, while a criterion for the existence of a $(V,\phi)$--connection in higher dimensions has been addressed only for ordinary vector bundles \cite{BS26}.
	Several of the motivating examples above, however, are genuinely higher dimensional, and some basic phenomena appear only when $\dim X\geq 2$. On a curve every connection in the usual sense is flat; in higher dimensions flatness is an extra condition, and integrable Higgs fields, flat connections and $\Lambda$-modules correspond to flat $(V,\phi)$--connections \cite{S92, T12}. Non-trivial foliations exist only when $\dim X\geq 2$. Finally, the existence of a	connection is no longer governed by degrees, as in the Atiyah--Weil criterion on
	curves; the obstruction is the Atiyah class \cite{A57}, and higher Chern classes enter the picture. Another major distinction from the curve case is the natural appearence of the logarithmic tangent sheaf in higher dimensions.  When $X$ is curve, one may simply consider the twisted tangent sheaf $T_X(-D)$ which is same as $T_X(-\log D)$ for the reduced divisor $D$, but they differ in higher dimensions.
	
	Just as ordinary $(V,\phi)$--connections extend the notion of usual connections on a vector bundle, it is a natural question to ask for an appropriate notion of \textit{parabolic} $(V,\phi)$--connections on parabolic vector bundles. This question was first achieved in the case of smooth projective curves by Alfaya--Biswas--Kumar--Singh in \cite{ABKS26}, where they introduced the notion of parabolic $(V,\phi)$-connections on a curve. However, their approach does not readily generalize to higher dimensions. One of the key points in the passage from curves to higher dimensional varieties, which is also one of the aims of the present paper, is to define the notion of residue for quasi-parabolic connections in higher-dimensional situation -- denoted by $\text{Res}^j_i(\nabla)$ below --  which matches with \cite{ABKS26} when $\dim X =1$. 
	
	More specifically, fix a Lie algebroid $(V,\phi)$ on $X$. Given a parabolic vector bundle $E_*$ with parabolic structure along a strict normal crossing divisor $D$, a quasi-parabolic $(V,\phi)$--connection on $E_*=(F_iE, \alpha_i)$ is a $(V, \phi)$--connection $\nabla: E \longrightarrow E \otimes V^*$ that preserves the quasi-parabolic filtration; see Definition \ref{def:quasi-parabolic-lie-algebroid-connection}. Dualizing the anchor map $\phi:V \longrightarrow T_X$, we consider the cokernel
	$$\Omega^1_X \overset{\phi^*}{\rightarrow} V^* \longrightarrow Q:=\text{cokernel}(\phi^*).$$
	When $X$ is curve, $D$ is a disjoint union of points $\{x_1, \cdots, x_d\}$. In this case, \cite{ABKS26} identifies $(K_X+D) \vert_{x_j}$ with $\mathbb C$ via the Poincare adjunction formula, and considers the map $\mathbb C \isom (K_X+D) \vert_{x_j} \longrightarrow Q \vert_{x_j}$ to define the residue. For $\dim X\ge 2$, the existence of a quasi-parabolic $(V,\phi)$--connection $\nabla_*\colon E_*\longrightarrow E_*\otimes V^*$ forces the the anchor map $\phi$ to factor through the logarithmic tangent sheaf under the natural inclusion $T_X(-\log D) \longhookrightarrow T_X$; see Proposition \ref{prop:quasi-parabolic-connection}. Dualization gives the map $\widetilde{\phi^*}:\Omega^1_X(\log D) \longrightarrow V^*$ which induces the $\mathcal O_X$-linear morphism
	$$\Omega^1_X(\log D)/\Omega^1_X \longrightarrow V^*/\phi^*(\Omega^1_X)=Q.$$
	Since $D=\sum_{j=1}^r D_j$ has simple normal crossing, $\Omega^1_X(\log D)/\Omega^1_X$ is canonically identified with $\bigoplus_{j=1}^r \mathcal O_{D_j}$. This induces the canonical morphisms
	$$\rho_j^{V}: \mathcal O_{D_j} \longrightarrow Q\vert_{D_j} \longrightarrow \frac{Q\vert_{D_j} }{\text{torsion}}:=Q_j.$$
	Write $\textnormal{Gr}^j_iE:=\big(\frac{F_iE}{F_{i+1}E}\big)\vert_{D_j}$. The parabolic $(V,\phi)$--connections are those quasi-parabolic $(V,\phi)$--connection whose residues $\text{Res}^j_i(\nabla):\textnormal{Gr}^j_iE\longrightarrow \textnormal{Gr}^j_iE \otimes Q_j$ satisfies
	$\text{Res}^j_i(\nabla)=\alpha_i \id_{\textnormal{Gr}^j_iE} \otimes \rho_j^{V}(1);$
	see Definition \ref{def:parabolic-lie-algebroid-connection}. In Remark \ref{rem:residue for curve case}, we show that our notion of parabolic $(V,\phi)$--connection agrees with \cite{ABKS26} when $X$ is a curve.

	In Section \ref{sec:atiyah sequence}, we construct the parabolic Lie algebroid analogue of the Atiyah sequence for a parabolic vector bundle $E_*$ on $X$, and prove that the sequence splits if and only if $E_*$ admits a (quasi)-parabolic $(V,\phi)$--connection. The main result of this section is the following:
	\begin{proposition}[Proposition \ref{prop:parabolic-atiyah}]
		Let $E_*$ be a parabolic vector bundle on $X$. Let $\mathcal{C}_{E_*, V}$ denote the sheaf of generalized parabolic $(V,\phi)$--connections on $E_*$. Let  $\mathcal{F}_{E_*} =\ker(\tau)$, where $\tau$ is the map \eqref{eq:tau}. Then $\mathcal{C}_{E_*, V}$ fits in a short exact sequence 
		$$ 0 \longrightarrow \mathcal{F}_{E_*} \longrightarrow \mathcal{C}_{E_*, V} \longrightarrow \mathcal{O}_X \longrightarrow 0 $$ 
	\end{proposition}
	It follows that a parabolic vector bundle $E_*$ admits parabolic $(V,\phi)$--connection if and only if the above sequence splits. We also show that $\mathcal{F}_{E_*}$ is locally free in Theorem \ref{lfthm}, which is crucially used in the final section to prove Theorem \ref{thm1}.
	
	Finally, using these theoretical tools, in Section \ref{sec:criterion for existence} we prove the following sufficient condition for the existence of a parabolic $(V,\phi)$--connection on such $E_*$ when $X$ has dimension at least $3$. This generalizes a result of Biswas and Singh \cite{BS26} for the usual $(V,\phi)$--connection to the parabolic $(V,\phi)$--connection; see also the result of Atiyah \cite[Proposition 21]{A57}.
	\begin{theorem}[Theorem \ref{restrictionthm}]
		\label{thm1}
		Let $X$ be a smooth irreducible projective variety over $k$ of dimension at least three, and let $L$ be a very ample line bundle on $X$. Suppose that the anchor of $(V,\phi)$ factors through a surjection
		\[
		V\twoheadrightarrow T_X(-\log D).
		\]
		Let $E_*$ be a parabolic vector bundle on $X$. For  $n$ sufficiently large and a general smooth hypersurface $X_n\in|L^{\otimes n}|$, restriction induces a bijection between the parabolic $(V,\phi)$--connections on $E_*$ and the parabolic $(V_n,\phi_n)$--connections on $E_*|_{X_n}$.
		In particular, $E_*$ admits a parabolic $(V,\phi)$--connection if and only if $E_*|_{X_n}$ admits a parabolic $(V_n,\phi_n)$--connection.
	\end{theorem} 
	
	The assumption of dimension being atleast $3$ in the above theorem is necessary due to the counterexample in dimension $2$ by Atiyah \cite{A57}; see also \cite{BG18}.	
	\section{Preliminaries}\label{sec:preliminaries}
	We fix an algebraically closed $k$ of characteristic zero as the base field once and for all. 
	\subsection{Some remarks on torsion sheaves}\label{subsection:torsion-sheaf}\hfill
	
	\smallskip
	We begin our discussion with some results on torsion subsehaves of a coherent sheaf, which will be used throughout the paper. Let $Y$ be a Noetherian scheme. A coherent sheaf $E$ of dimension $d=\dim (\text{Supp}(E))$ admits a unique filtration \cite[Definition 1.1.4]{HL} 
	\[0\subset T_0E\subset\cdots\subset T_{d-1}E\subset T_dE=E\]
	where $T_iE$ denotes the maximal subsheaf of $E$ of dimension at most $i$, for $i=1,\ldots,d$. The \textit{torsion subsheaf} of $E$ is defined as $$\Tor(E):=T_{d-1}(E) .$$ When $Y$ is integral, this coincides with the usual notion of torsion subsheaf of $E$ defined via torsion elements. When $Y$ is an equidimensional scheme, for example a strict normal crossing divisor on a variety, it is clear from the description above that $\Tor(E)$ is the maximal subsheaf of $E$ whose support does not contain any irreducible component of $Y$.
	
	\begin{lemma}\label{lem:tor-open}
		Let $Y$ be an equidimensional Noetherian scheme, for instance a strict
		normal crossing divisor on a smooth variety. 
		Let $\mc{G}$ be a coherent
		sheaf on $Y$. Let $\operatorname{tor}(\mc{G})\subset\mc{G}$ be the torsion subsheaf of
		$\mc{G}$ as above. Then for every open $U\subset Y$,
		\[
		\operatorname{tor}(\mc{G}|_U)=\operatorname{tor}(\mc{G})|_U
		\quad\text{and}\quad
		\bigl(\mc{G}/\operatorname{tor}(\mc{G})\bigr)\big|_U
		\cong\mc{G}|_U/\operatorname{tor}(\mc{G}|_U).
		\]
	\end{lemma}
	\begin{proof}
		The irreducible components of $U$ are the nonempty intersections $U\cap Y_j$
		with the irreducible components $Y_j$ of $Y$, and they have the same generic	points. Hence, for every open $V\subset U$, both
		$\operatorname{tor}(\mc{G}|_U)(V)$ and $\operatorname{tor}(\mc{G})(V)$ consist
		of the sections $s\in\mc{G}(V)$ whose germs vanish at the generic points of $Y$
		lying in $V$. This proves the first equality. The second follows from the short exact sequence
		\[0\longrightarrow \Tor(\mc G)\longrightarrow\mc G \longrightarrow\mc{G}/\Tor(\mc{G})\longrightarrow 0\]
		and because
		restriction to an open subset is exact.
	\end{proof}
	\begin{lemma}\label{lem:regular-divisor}
		Let $Z$ be a Noetherian scheme, let $H\subset Z$ be an effective Cartier
		divisor, and let $\mc{E}$ be a coherent sheaf on $Z$. Then
		$\mathcal{T}or_1^{\mc{O}_Z}(\mc{E},\mc{O}_H)=0$ if and only if $H$ contains no
		associated point of $\mc{E}$. In particular, if
		$0\to\mc{E}'\to\mc{E}''\to\mc{E}\to0$ is exact and $H$ contains no associated
		point of $\mc{E}$, then $0\to\mc{E}'|_H\to\mc{E}''|_H\to\mc{E}|_H\to0$ is exact.
	\end{lemma}
	
	\begin{proof}
		Both conditions are local on $Z$, so it suffices to work on an open subset $U\subset Z$ on which $H$
		is defined by a single equation $s\in\mc{O}_Z(U)$. Since $H$ is an effective
		Cartier divisor, $s$ is a non-zero-divisor on $\mc{O}_U$, so\, $0\longrightarrow\mc{O}_U\xrightarrow{\,s\,}\mc{O}_U\longrightarrow
		\mc{O}_{H\cap U}\longrightarrow 0$
		is a free resolution of $\mc{O}_{H\cap U}$. Tensoring it with $\mc{E}|_U$ gives
		\[
		\mathcal{T}or_1^{\mc{O}_Z}(\mc{E},\mc{O}_H)\big|_U\cong
		\mc{K}:=\ker\bigl(\mc{E}|_U\xrightarrow{\,s\,}\mc{E}|_U\bigr).
		\]
		
		Suppose $x\in H\cap U$ is an associated point of $\mc{E}$. Then there is a
		nonzero $e\in\mc{E}_x$ annihilated by the maximal ideal of $\mc{O}_{Z,x}$. Since
		$s_x$ lies in this ideal, $s_xe=0$, so $\mc{K}_x\neq0$.
		Conversely, suppose $\mc{K}\neq0$, and let $x$ be an associated point of
		$\mc{K}$. Since $\mc{K}\subset\mc{E}|_U$, the point $x$ is also an associated
		point of $\mc{E}$. Moreover $x\in H$, because $s$ is a unit on $U\setminus H$,
		so $\mc{K}$ is supported on $H\cap U$.
		
		The last assertion follows from the associated long exact $\mc{T}or$ sequence.
	\end{proof}
	
	\begin{lemma}\label{lem:torsion-regular-divisor}
		Let $Z$ be an integral projective scheme over $k$, and let $\mc{G}$ be a coherent
		sheaf on $Z$.
		\begin{enumerate}[(a)]
			\item There is an embedding $\mc Q:=\mc{G}/\Tor(\mc{G})\hookrightarrow \mc E$ into a locally free sheaf
			$\mc E$ on $Z$.
			\item Fix such an embedding for $\mc Q$ and put $\mc C:=\mc E/\mc Q$. Let $D\subset Z$ be a smooth irreducible
			effective Cartier divisor containing no associated point of $\Tor(\mc G)$ and no
			associated point of $\mc C$. Then the natural map $\Tor(\mc G)|_D\to\mc{G}|_D$ is
			injective with image $\operatorname{tor}(\mc{G}|_D)$. Consequently
			\[
			\bigl(\mc{G}/\operatorname{tor}(\mc{G})\bigr)\big|_D\;\cong\;
			(\mc{G}|_D)\big/\operatorname{tor}(\mc{G}|_D).
			\]
		\end{enumerate}
	\end{lemma}
	
	\begin{proof}
		(a) The natural map $\mc Q\to \mc Q^{\vee\vee}$ is an isomorphism at the generic point
		of $Z$, so its kernel is torsion. As $\mc Q$ is torsion-free, the map is injective.
		Choose an ample line bundle $\mc{O}_Z(1)$. For $m\gg0$ there is a surjection
		$\mc{O}_Z(m)^{\oplus N}\twoheadrightarrow \mc Q^{\vee}$. Dualizing it gives an
		injection $\mc Q^{\vee\vee}\hookrightarrow\mc{O}_Z(-m)^{\oplus N}=:V$, and after composing with $\mc Q\hookrightarrow \mc Q^{\vee\vee}$, we get
		$\mc Q\hookrightarrow V$.
		
		\smallskip
		\noindent
		(b) We prove the statement in two steps.
		
		\noindent
		\emph{\underline{Step 1:}}  Since $\mc Q:= \mc{G}/\Tor(\mc G)$ is torsion-free on the integral
		scheme $Z$, its only associated point is the generic point of $Z$, which does not
		lie in $D$. By hypothesis, $D$ contains no associated point of $\mc C$. So
		Lemma~\ref{lem:regular-divisor} gives exact sequences
		\begin{align}
			&0\to\Tor(\mc G)|_D\to\mc{G}|_D\to \mc Q|_D\to0, \label{eq:restr-T}\\
			&0\to \mc Q|_D\to \mc E|_D\to \mc C|_D\to0. \label{eq:restr-V}
		\end{align}
		In particular, $\Tor(\mc G)|_D\to\mc{G}|_D$ is injective, and $\mc Q|_D$ is torsion-free on the smooth scheme $D$.
		
		\smallskip
		\noindent
		\emph{\underline{Step 2:}} Next, we claim that $\Tor(\mc G)|_D$ is torsion on $D$. As $D$ is irreducible, this amounts to $\textnormal{Supp}(\Tor(\mc G)|_D)\neq D$. By assumption, $\dim D=\dim Z-1$. Let $S$ be an irreducible component of
		$\operatorname{Supp}(\Tor(\mc G))$. Since $\Tor(\mc G)$ is torsion, $S\neq Z$, so
		$\dim S\le\dim Z-1$. The generic point of $S$ is an associated point of $\Tor(\mc G)$,
		hence not in $D$. So $S\cap D$ is a proper closed subset of $S$, and
		$\dim(S\cap D)\le\dim Z-2$. Therefore
		$\operatorname{Supp}(\Tor(\mc G)|_D)=\operatorname{Supp}(\Tor(\mc G))\cap D \neq D$. It follows from \eqref{eq:restr-T} and the maximality of $\Tor(\mc G|_D)$ that $\Tor(\mc G)|_D\subseteq\Tor(\mc{G}|_D)$.
		
		\noindent On the other hand, since $\mc Q|_D$ is torsion-free,  $\Tor(\mc{G}|_D)$ maps to zero in
		$\mc Q|_D$ in \eqref{eq:restr-T}.  Thus, $\Tor(\mc{G}|_D)\subseteq\Tor(\mc G)|_D$. 
		Hence
		$\Tor(\mc G)|_D=\Tor(\mc{G}|_D)$, and \eqref{eq:restr-T} identifies $\mc Q|_D$
		with $(\mc{G}|_D)\big/\Tor(\mc{G}|_D)$.
	\end{proof}
	
	\noindent
	The next lemma shall be used in Section \ref{sec:criterion for existence}.
	\begin{lemma}\label{lem:torsion-free-quotient-restricts}
		Let $X$ be a smooth connected projective variety of dimension at least $3$ over $k$, let
		$L$ be a very ample line bundle on $X$, let $D=\sum_{j=1}^{r}D_j$ be a strict
		normal crossing divisor, and let $Q$ be a coherent sheaf on $X$. For a general
		$Y\in|L|$, writing $Y_j:=Y\cap D_j$, the following hold for every
		$j=1,\cdots,r$.
		\begin{enumerate}[(i)]
			\item $Y$ is smooth and irreducible. The scheme $Y_j$ is smooth, it is an irreducible
			effective Cartier divisor on $D_j$ with $\mc{O}_{D_j}(Y_j)\cong L|_{D_j}$.
			\item The natural map $\operatorname{tor}(Q|_{D_j})|_{Y_j}\to Q|_{Y_j}$ is
			injective with image $\operatorname{tor}(Q|_{Y_j})$. Consequently
			\[
			\Bigl(\frac{Q|_{D_j}}{\Tor(Q|_{D_j})}\Bigr)
			\Big|_{Y_j}
			\;\cong\;\frac{Q|_{Y_j}}{\Tor\bigl(Q|_{Y_j}\bigr)}.
			\]
		\end{enumerate}
		Here, for a coherent sheaf $\mc{E}$ on a smooth scheme
		$W$, $\operatorname{tor}(\mc{E})$ denotes the torsion subsheaf; see the beginning
		of \S\ref{subsection:torsion-sheaf}. In particular, if $\dim D_j=1$, then $Y_j$
		is a finite reduced set and $\operatorname{tor}(Q|_{Y_j})=0$.
	\end{lemma}
	
	\begin{proof}
		For each $j=1,\cdots,r$, apply Lemma~\ref{lem:torsion-regular-divisor}(a) to $Z=D_j$, which
		is integral and projective, and to $\mc{G}_j:=Q|_{D_j}$. This gives
		\[
		T_j:=\operatorname{tor}(\mc{G}_j),\qquad \mc Q_j:=\mc{G}_j/T_j\hookrightarrow \mc{E}_j,
		\qquad \mc C_j:=\mc{E}_j/\mc Q_j,
		\]
		with $\mc{E}_j$ locally free on $D_j$. 
		
		\noindent
		Let $A$ be the finite set consisting of the generic points of $D_j$ and the associated points of $T_j$ and of
		$\mc C_j$, for all
		$j=1,\ldots,r$. By Bertini's theorem, a general member $Y\in|L|$ satisfies the conditions of $(i)$, as well as $Y$ contains no point of $A$. Here, we note that the condition $\dim X\ge 3$ implies $\dim D_j\ge2$, which ensures irreducibility of $Y_j$ for a general choice of $Y$.
		Now, since
		$Y_j\subset D_j$ and $Y_j\subset Y$, we have
		$\mc{G}_j|_{Y_j}=(Q|_{D_j})|_{Y_j}=Q|_{Y_j}=(Q|_Y)|_{Y_j}$. Applying
		Lemma~\ref{lem:torsion-regular-divisor}(b) applied to
		$(Z,D,\mc{G})=(D_j,Y_j,\mc{G}_j)$, we get $(ii)$.
	\end{proof}
	
	\noindent
	The following lemma 
	\begin{lemma}\label{lem:modulo-tor-injection}
		Let $X$ be a smooth connected projective variety over $k$. Let $D=\sum_{j=1}^r D_j$ be a strict normal crossing divisor, and let $E$ be a coherent sheaf on $X$. Denote $F:=E|_D$. The induced map 
		$\varphi:F \longrightarrow \bigoplus_{j=1}^r \frac{F|_{D_j}}{\Tor(F|_{D_j})}$
		satisfies $\ker (\varphi)=\Tor(F)$. Therefore, there exists an injective map 
		$\frac{F}{\Tor(F)} \longhookrightarrow \bigoplus_{j=1}^r \frac{F|_{D_j}}{\Tor(F|_{D_j})}.$
	\end{lemma}
	
	\begin{proof}
		Since $\oplus_{j=1}^r (F|_{D_j})\big/\Tor(F|_{D_j})$ is torsion free, $\varphi(\Tor(F))=0$. Thus, $\Tor(F) \subset \ker (\varphi)$. Conversely, let $U$ be an open set in $X$ and let $s \in \ker(\varphi|_U)$. Let $\eta_j$ denote the generic point of the irreducible divisor $D_j$. One has $\bigl((F|_{D_j})\big /\Tor(F|_{D_j})\bigr)_{\eta_j}\,=\,(F|_{D_j})_{\eta_j}$, since $\Tor(F|_{D_j})$ has support strictly smaller than $D_j$. Therefore $s_{\eta_j}=0$ in $(F|_{U \cap D_j})_{\eta_j}$.  It follows that the support of $s$ in each of $U \cap D_j$ is atleast of codimension $1$ for every open set $U \subset X$. Thus, $s \in \Tor(F)$. This implies $\ker(\varphi) \subset \Tor(F)$, and thus, $\ker (\varphi) = \Tor(F)$. 
	\end{proof}
	
	\medskip
	\subsection{Lie algebroid connections}\hfill\\
	
	\noindent
	In what follows, $X$ will denote a smooth connected projective variety over $k$ unless stated otherwise.
	\begin{definition}\label{def:lie-algebroid}
		A \textit{Lie algebroid} on $X$ is an algebraic vector bundle $V$ on $X$,
		together with an ${\mathcal{O}}_X$--linear homomorphism $$\phi : V  \longrightarrow T_X$$ 
		called the {\it anchor
			map}, and a structure of a $k$--Lie algebra on  $V$
		$$
		[-, \,-]  : V \otimes V  \longrightarrow V
		$$
		such that $$[s,\, f\cdot t]  =  f \cdot [s,\, t]+\phi(s)(f) \cdot t$$ for all locally defined  sections $s,\, t$ of $V$ and all locally defined regular functions $f$ on $X$.
	\end{definition}
	The dual of the anchor map $\phi: V\to T_X$ gives rise to the following maps: 
	\begin{align}\label{eq:q-map}
		\phi^*\,:\,\Omega_X^1\longrightarrow V^*,\,\,\,\, q\,:\, V^* \longrightarrow Q := \coker(\phi^*).
	\end{align}
	Here, we make a remark that the Lie bracket does not play a role in what follows.\\
	
	\noindent
	The next example of Lie algebroid shall be useful throughout our discussion.
	\begin{example}\label{ex1}
		Let $D=\sum_{i=1}^r D_i$ be a strict normal crossing divisor on $X$, meaning each component $D_i$ is smooth and they intersect each other transversally. Let $V=T_X(-\log D)$ denote the \textit{logarithmic tangent bundle}, which is the subsheaf of the tangent bundle $T_X$ consisting of those derivations $\theta: \mc{O}_X\to \mc{O}_X$ which satisfy $\theta(\mc O_X(-D)) \subset \mc O_X(-D)$\,, where $\mc{O}_X(-D)$ denotes the ideal sheaf of $D$.
		We refer to \cite[Definition 1.1]{dunham} for more details. If $(z_1,z_2,\cdots,z_n)$ are the local coordinates of $X$ in an open subset $U\subset X$, and if $U\cap D = (z_1z_2\cdots z_k =0)$, then $T_X(-\log D)|_U$ is generated by the tangent vectors 
		{\Small \[z_1\frac{\partial}{\partial z_1},z_2\frac{\partial}{\partial z_2},\cdots, z_k\frac{\partial}{\partial z_k},\frac{\partial}{\partial z_{k+1}},\cdots,\frac{\partial}{\partial z_n}\,.\]}
		The restriction of the Lie bracket on $T_X$ induces a Lie bracket on $T_X(-\log D)$, which makes $V=T_X(-\log D)$ together with the inclusion map $T_X(-\log D)\longhookrightarrow T_X$ a Lie algebroid. One has the residue sequence
		$$0 \longrightarrow \Omega_X^1 \longrightarrow \Omega_X^1(\log D) \xrightarrow{\res} \bigoplus_{i=1}^r \mc O_{D_i} \longrightarrow 0\,,$$ 
		which implies $Q\simeq \bigoplus_{i=1}^r \mc O_{D_i}$ in \eqref{eq:q-map}, and the map $q$ coincides with the map $\mathrm{res}$ above.
	\end{example}
	
	\begin{definition}
		\label{def:lie-algebroid-connection}
		Take a Lie algebroid $(V, \phi)$ on $X$.
		A \emph{Lie algebroid connection}, or a \textit{$(V, \phi)$--connection} on a vector bundle $E$ on $X$ 
		is a $k$--linear morphism 
		$
		\nabla : E \longrightarrow E \otimes V^*
		$
		such that $$\nabla (fs) = f \nabla (s) + s\otimes \phi^*(df) $$  for any locally
		defined section $s$ of $E$ and any locally defined
		regular function $f$ on $X$. 
	\end{definition}
	\smallskip
	\section{Parabolic vector bundles and parabolic Lie algebroid connections}\label{section:parabolic bundle and lie algebroid connection}
	The following definition of parabolic vector bundles is due to Maruyama and Yokogawa \cite[Definition 1.1.1]{MY92}. As before, $X$ denotes a connected smooth projective variety over $k$.
	\begin{definition}\label{def:parabolic-bundle}
		let $D$ be an effective divisor on $X$. Let $E$ be a locally free coherent $\mc O_X$-module. A \textit{quasi-parabolic
			structure} on $E$ over $D$ is a filtration by locally free subsheaves
		$$E=: F_1E\supset F_2E\supset \cdots \supset F_{\ell+1}E=E(-D),$$
		where $E(-D)=E \otimes_{\mc O_X}\mc{O}_X(-D)$. The integer $\ell$ is called the
		\textit{length} of the filtration. A \textit{parabolic structure} is a quasi-parabolic structure, as
		above, together with a system of parabolic weights ${\alpha_1,\cdots,\alpha_\ell}$ such that
		$0 \le \alpha_1 < \alpha_2 <
		\cdots< \alpha_{\ell} < 1$; the weight $\alpha_i$ corresponds to $F_iE$.
		\noindent
		
		We shall sometimes suppress the data of the parabolic filtration and weights, and denote a (quasi-)parabolic vector bundle by the notation $E_*$, when there is no scope of confusion. We shall make the standing assumption that $\frac{F_iE}{F_{i+1}E}$ are locally free $\mc{O}_D$-modules for all $i=1,\ldots,\ell$; see \cite[Definition 3.1]{Yok95}.
	\end{definition}
	
	Given two parabolic vector bundles $E_*$ and $F_*$, there is a notion of the parabolic dual $E_*^*$, parabolic tensor product $E_*\otimes F_*$ and the sheaf of parabolic morphisms $\mc{P}ar\mc{H}om(E_*,F_*)$; see \cite{MY92} and \cite{Yok95}. Each of these sheaves can be equipped with a parabolic structure. The \textit{trivial parabolic structure} on a vector bundle $E$ is given by the one-step filtration $$E=F_1E\supset F_2E= E(-D)$$ together with $\alpha_1=0$. When $E_*$ is given the trivial parabolic structure, we shall often make no distinction between $E$ and $E_*$.
	\begin{remark}
		The definition of parabolic vector bundles given above  was further generalized to parabolic structures on arbitrary coherent sheaves by Yokogawa \cite{Yok95}. The Maruyama-Yokogaya convention has been widely used by several authors, including Biswas \cite{Bis97}, Borne \cite{Bor07} and others. As shown in \cite[p. 599]{Bis98}, one can also define parabolic vector bundles by giving a collection of filtrations and weights on each component of the divisor $D$ in question. There are other definitions of parabolic vector bundles in higher dimensions by some authors in literature as well, using multi-indices instead of a single index as above. We refer to \cite[\S~2.3]{IS07} for a  survey and comparison of these different notions. In this article, we shall work with the Maruyama-Yokogawa convention.  
	\end{remark}
	
	\begin{definition}\label{def:quasi-parabolic-lie-algebroid-connection}
		Let $(V,\phi)$ be a Lie
		algebroid on $X$. A \textit{quasi-parabolic $(V,\phi)$--connection} on a quasi-parabolic vector bundle $E_*$  is a $(V,\phi)$--connection
		$\nabla\,:\, E \longrightarrow E\otimes V^*$ (see Definition \ref{def:lie-algebroid-connection}) which preserves the quasi-parabolic filtration over $D$, meaning $\nabla$ satisfies $$\nabla(F_iE)\subset F_iE\otimes V^*$$ 
		for all $i=1,\ldots,\ell+1$.
		A quasi-parabolic $(V,\phi)$--connection on $E_*$ shall be denoted as $\nabla_*: E_*\longrightarrow E_*\otimes V^*$.
	\end{definition} 
	
	\noindent
	The next lemma, although technical in nature, will be very useful.
	\begin{lemma}\label{lem:preserves-components}
		Let $D=\sum_{j=1}^rD_j$ be a strict normal crossing divisor on $X$, let
		$(V,\phi)$ be a Lie algebroid, and let $\nabla:E\to E\otimes V^*$ be a
		$(V,\phi)$--connection such that $\nabla(E(-D))\subset E(-D)\otimes V^*$; this holds, for
		instance, when $\nabla$ is a quasi-parabolic $(V,\phi)$--connection on $E_*$. Then
		\[
		\nabla\bigl(E(-B)\bigr)\subset E(-B)\otimes V^*
		\]
		for every effective divisor $B=\sum_j m_jD_j$ with $m_j\ge0$. In particular,
		$\nabla(E(-D_j))\subset E(-D_j)\otimes V^*$ for every $j$.
	\end{lemma}
	
	\begin{proof}
		The statement is local, so we work near a point $x\in X$. Choose an open
		neighbourhood $U$ of $x$ with the following properties:
		\begin{itemize}
			\item $E|_U$ has a frame $e_1,\dots,e_n$;
			\item $V^*|_U$ has a frame $v_1,\dots,v_m$;
			\item there are local coordinates $z_1,\dots,z_d$ on $U$ with
			$D\cap U=\{z_1\cdots z_k=0\}$ and $D_j\cap U=\{z_j=0\}$ for $j\le k$,
			the other components of $D$ not meeting $U$.
		\end{itemize}
		
		If $g\in\mc{O}_X(U)$ is a local equation of an effective divisor $B$, then
		$E(-B)|_U=g\,E|_U$. Since $V^*$ is locally free, tensoring with $V^*$ is exact,
		and therefore
		\begin{equation}\label{eq:twist}
			E(-B)\otimes V^*\big|_U=g\cdot\bigl(E\otimes V^*\bigr)\big|_U
			=\bigoplus_{i,r}g\,\mc{O}_U\,(e_i\otimes v_r) .
		\end{equation}
		Now, the function
		$h:=z_1\cdots z_k$ is a local equation of $D\cap U$. By the Leibniz rule,
		\[
		e_1\otimes\phi^*(dh)=\nabla(he_1)-h\,\nabla (e_1) .
		\]
		By hypothesis $\nabla(he_1)\in E(-D)\otimes V^*$, and clearly
		$h\,\nabla (e_1)\in h\cdot(E\otimes V^*)=E(-D)\otimes V^*$. Hence
		$e_1\otimes\phi^*(dh)\in E(-D)\otimes V^*$. Writing
		$\phi^*(dh)=\sum_{r=1}^m c_r\,v_r$ and replacing $g=h$ and $B=D$ in \eqref{eq:twist}, we get
		\[e_1\otimes\phi^*(dh)=\sum_{r=1}^m e_1\otimes c_r\,v_r\in \bigoplus_{i,r}h\mc{O}_U(e_i\otimes v_r)\]
		which implies $c_r\in h\,\mc{O}_U$ for all $1\le r\le m$. That is, $\phi^*(dh)\in h\,V^*|_U$.
		
		\noindent
		Next, we claim that
		$\phi^*(dz_j)\in z_j\,V^*$ for each $j\le k$. Write $\phi^*(dz_j)=\sum_{r=1}^m b_r\,v_r$. We will show that $b_r\in z_j\,\mc{O}_U$ for all $r$, which will prove our claim.
		Put
		$h_i:=\prod_{l\neq i}z_l$, so that $dh=\sum_{i\le k}h_i\,dz_i$. By above,
		\[
		\sum_{i\le k}h_i\,\phi^*(dz_i)=\phi^*(dh)\in h\,V^*|_U\subset z_j\,V^*|_U .
		\]
		For $i\neq j$, the function $h_i$ is divisible by $z_j$, which implies
		$h_j\,\phi^*(dz_j)\in z_j\,V^*$. This says \begin{align}\label{ee}
			h_j\,b_r\in z_j\,\mc{O}_U\,\,\,\text{for all}\,\,\,1\le r\le m.
		\end{align} 
		\begin{enumerate}[$\bullet$]
			\item 
			Let $y\in D_j\cap U$. Since $D_j$ is smooth, the ring
			$\mc{O}_{D_j,y}=\mc{O}_{X,y}/(z_j)$ is a regular local ring, hence a domain.
			Since the components of $D$ are distinct and meet transversally, the image of
			$z_l$ in this ring is nonzero for every $l\neq j$, so the image of $h_j$ is
			nonzero. It follows from \eqref{ee} that $b_r\in z_j\,\mc{O}_{X,y}$. 
			\item If  $y\in U\setminus D_j$,
			the function $z_j$ is a unit in $\mc{O}_{X,y}$, so the same holds there.
		\end{enumerate} Thus
		$b_r\in z_j\,\mc{O}_U$ for all $r$, which implies $\phi^*(dz_j)=\sum_r b_r\,v_r\in z_j\,V^*|_U$.
		
		\medskip		
		\noindent
		Finally, let $g:=\prod_{j\le k}z_j^{m_j}$ be a local equation of
		$B\cap U$. As $\phi^*(dz_j)\in z_j\,V^*|_U$, we get
		\[
		\phi^*(dg)=\sum_{j\le k,\;m_j\ge1}m_j\,\frac{g}{z_j}\,\phi^*(dz_j)
		\in g\,V^*|_U .
		\]
		Let $s$ be a local section of $E(-B)$, and write $s=g\,t$ with $t$ a local
		section of $E$. We have
		\[
		\nabla s=\nabla(g\,t)=g\,\nabla t+t\otimes\phi^*(dg).
		\]
		The right-hand side lies in $g\cdot(E\otimes V^*)$, because
		$\phi^*(dg)\in g\,V^*$. It follows that $\nabla s\in E(-B)\otimes V^*$.
		
		\noindent
		Taking $B=D_j$ gives the last assertion.
	\end{proof}
	
	\noindent
	The next proposition proves a crucial property of quasi-parabolic connections, which shall be very useful. 
	\begin{proposition}\label{prop:quasi-parabolic-connection}
		Let $D=\sum_{j=1}^{r}D_j$ be a strict normal crossing divisor on $X$.  Let $E_*$ be a vector bundle with quasi-parabolic structure over $D$. 
		Suppose $E_*$ admits a 
		quasi-parabolic $(V,\phi)$--connection $\nabla_*\colon E_*\longrightarrow E_*\otimes V^*$. Then the anchor map $\phi$ factors through the logarithmic
		tangent sheaf:
		$$\phi(V)\subset T_X(-\log D).$$
	\end{proposition}
	
	\begin{proof}
		We prove the assertion component-wise. More precisely, fix an irreducible component $D_j$ of $D$. It is enough to show that
		$$\phi(V)\subset T_X(-\log D_j),$$
		because, for a strict normal crossing divisor, we have $T_X(-\log D)=\bigcap_{j=1}^r T_X(-\log D_j)$.
		
		\noindent
		Let us denote by $I_j:=\mathcal O_X(-D_j)$
		the ideal sheaf of $D_j$. Since $\nabla$ is quasi-parabolic, Lemma \ref{lem:preserves-components} gives
		\begin{equation} \label{e2}
			\nabla(I_jE)\subset I_jE\otimes V^*.
		\end{equation}

		Note that $E|_{D_j} \cong (E/I_jE)$. We consider the restriction $E\otimes V^* \longrightarrow (E\otimes V^*)|_{D_j} \cong (E/I_jE) \otimes V^*|_{D_j}$. Composing $\nabla|_{I_jE}$ with this restriction
		map to $D_j$, we get
		$$I_jE
		\xrightarrow{\ \nabla\ }
		E\otimes V^*
		\longrightarrow
		(E/I_jE)\otimes V^*|_{D_j}.
		$$
		Since $E/I_jE \cong E|_{D_j}$, this gives a $k$-linear map
		\begin{equation} \label{e3}
			\mathbb D_j:I_jE\longrightarrow E|_{D_j}\otimes V^*|_{D_j}. 
		\end{equation}
		However, by \eqref{e2}, the image of $\nabla(I_jE)$ is contained in
		$I_jE\otimes V^*$. Hence its restriction to $D_j$ is zero. Therefore
		\begin{equation} \label{e4}
			\mathbb D_j=0.
		\end{equation}
		Let $f$ be a local section of $I_j$, and let $s$ be a local section of
		$E$. Then $fs$ is a local section of $I_jE$. Applying the Leibniz rule,
		we get
		$$\nabla(fs)=f\nabla(s)+s\otimes \phi^*(df).$$
		Restricting this equality to $D_j$, the  term $f\nabla(s)=0$ since
		$f|_{D_j}=0$. Thus
		\begin{equation}
			\mathbb D_j(fs)=s|_{D_j}\otimes \phi^*(df)|_{D_j}. 
		\end{equation}
		On the other hand, $\mathbb D_j=0$ by \eqref{e4}. Hence $s|_{D_j}\otimes \phi^*(df)|_{D_j}=0$ for every local section $s$ of $E$ and every local section $f\in I_j$.
		
		We choose a trivialization (or a  local frame) $E \vert_{U} \cong \mc O_U^{\oplus n}$.  We choose local sections $e_1,\dots,e_n$ of generating $E \vert_{U}$ as a free $\mc O_U$ module. Then we have $e_i|_{D_j}\otimes \phi^*(df)|_{D_j}=0$ for every $i=1,\dots,n$. Since $e_1|_{D_j},\dots,e_n|_{D_j}$ generates the sheaf $E|_{U \cap D_j}$ as a free $\mc O_{D_j\cap U}$ module, we conclude that
		\begin{align}\label{em}
			\phi^*(df)|_{D_j}=0
		\end{align}
		for every local section $f\in I_j$. We consider the conormal bundle $I_j/I_j^2$. If locally $D_j$ is defined by one equation $z_j$, then $I_j=(z_j)$ and $I_j/I_j^2=(z_j)/(z_j^2)$. There is a natural map 
		$$I_j/I_j^2 \longrightarrow \Omega^1_X \vert_{D_j},$$
		defined by $[f] \longrightarrow df \vert_{D_j}$. The map is well defined since if $[f] \in I_j^2$, then it is of the form $h \cdot g$ for $h, g \in I_j$. Then $df=hdg+gdh$ which vanishes when restricted to $D_j$, since both $g, h$ vanishes on $D_j$. This gives a natural inclusion
		$$ I_j/I_j^2 \longhookrightarrow \Omega^1_X \vert_{D_j}.$$
		Composing with the dual of the anchor map, we get the map
		$$\overline{\phi_j}^*\,:\,I_j/I_j^2 \longhookrightarrow V^* \vert_{D_j},$$
		which is defined by $[f] \longrightarrow \phi^* (df) \vert_{D_j}$. As $\phi^* (df) \vert_{D_j}\,=\,0$ by \eqref{em}, it follows that the map $\overline{\phi_j}^*=0$.
		
		\noindent
		Let $v$ be a local section of $V$. We have 
		$$\phi^* (df)(v)\,=\,df(\phi(v))=\phi(v)(f).$$
		The equality $\phi^* (df) \vert_{D_j}=0$ means that the local section $\phi^* (df)(v)$ after restricting to $D_j$ vanishes. Therefore $\phi^* (df)(v)\vert_{D_j}=0$, consequently, we get $\phi(v)(f) \vert_{D_j}=0$. Thus, $\phi(v)(f) \in I_j$ for every local section $f \in I_j$ and for every local section $v \in V$. In other words, $\phi(v)$ preserves the ideal sheaf $I_j$. This means precisely that $\phi(v)\in T_X(-\log D_j)$.	Since this holds for every local section $v$ of $V$, we obtain
		$$\phi(V)\subset T_X(-\log D_j).$$
		By the remark made at the beginning of the proof, we are done.
	\end{proof}
	
	\medskip\noindent
	\subsection{Parabolic Lie algebroid connections in higher dimension}\label{subsection:parabolic lie algebroid connection}\hfill\\
	
	Next, we aim to extend the notion of parabolic $(V,\phi)$--connections defined in \cite{ABKS26} for curves (i.e. when $\dim(X)=1$) to higher dimensions. As before, let $D=\sum_{j=1}^r D_j$ have strict normal crossings. 
	Let $\nabla_*$ be a quasi-parabolic $(V,\phi)$--connection on $E_*$, and let $\nabla_i := \nabla\big|_{F_iE}$. For each $i=1,\cdots,\ell$, we get a diagram
	{\Small \begin{equation}
			\begin{tikzcd}[column sep=large]
				0 \arrow[r] & F_{i+1}E \arrow[r] \arrow[d,"\nabla_{i+1}"']
				& F_iE \arrow[r] \arrow[d,"\nabla_i"']
				& \dfrac{F_iE}{F_{i+1}E} \arrow[r] \arrow[d,"\overline \nabla_i"]
				& 0 \\
				0 \arrow[r] & F_{i+1}E\otimes V^* \arrow[r]
				& F_iE\otimes V^* \arrow[r]
				& \dfrac{F_iE}{F_{i+1}E}\otimes V^* \arrow[r]
				& 0 
			\end{tikzcd}
	\end{equation}}
	where $\overline{\nabla}_i$ is the natural induced map. Recall the map $q: V^* \to Q$ from \eqref{eq:q-map}, and let $\Tor (Q|_{D_j})$ denote the torsion subsheaf of $Q|_{D_j}$ as an $\mc{O}_{D_j}$-module. Set {\small $$Q_j:=\frac{Q|_{D_j}}{\Tor(Q|_{D_j})}\,\,\,\text{for}\,\,\,j	\in[1,r]\,.$$ }
	Let us denote the composition of $q:V^* \to Q$ with the projection $Q \to Q_j$ by the symbol
	\begin{align*}
		q_j\,:\,V^* \longrightarrow Q_j\,.
	\end{align*}
	By a slight abuse of notation, let us denote the following induced map by the same symbol $q_j$ :
	$$q_j\,:\,V^*|_{D_j} \longrightarrow Q_j.$$ 
	Denote  $\text{Gr}^{j}_{i}E:=\Bigl(\frac{F_iE}{F_{i+1}E}\Bigr)\Big|_{D_j}$ for  $i=1,\ldots,\ell$ and $j=1,\cdots,r$. We define the ``$Q_j$-valued residue"
	$$\Res_i^j(\nabla)$$
	as the composition of  $\overline{\nabla}_i\big|_{D_j}$  followed by $\id\otimes q_j$\,:
	
	\begin{align} \label{eqn:residue}
		\Res_i^j(\nabla) \,:\, \text{Gr}^{j}_{i}E \xrightarrow{\,\,\overline{\nabla}_i|_{_{D_j}}\,\,} \text{Gr}_{i}^{j}E\otimes V^*|_{D_j}
		\xrightarrow{\,\,\id\otimes q_j\,\,} \text{Gr}_{i}^{j}E\otimes Q_j.
	\end{align}
	Since $\nabla_*$ is a quasi-parabolic connection,  Proposition \ref{prop:quasi-parabolic-connection} implies that the anchor map $\phi:V\to T_X$ factors through the subsheaf $T_X(-\log D)\subset T_X$ . Equivalently, the dual of the anchor map $\phi^*:\Omega^1_X \longrightarrow V^*$ extends to a map $$\widetilde{\phi^*}:\Omega^1_X(\log D) \longrightarrow V^*\,.$$
	This induces an $\mc{O}_X$-linear morphism
	\begin{equation}
		\Omega^1_X(\log D)/ \Omega^1_X \longrightarrow V^*/\phi^*(\Omega^1_X)=Q.
	\end{equation}
	
	As $D$ has strict normal crossings, we can canonically identify $\Omega^1_X(\log D)/ \Omega^1_X  \cong \bigoplus_{j=1}^r \mc O_{D_j}\,.$
	Thus for each $j=1,\cdots,r$, we get the induced canonical maps
	\begin{equation}\label{eqn:rho-map}
		\rho_j^V\,:\,\mc O_{D_j} \longrightarrow  Q \vert_{D_j} \longrightarrow Q_j\,.
	\end{equation}
	
	\begin{definition}\label{def:parabolic-lie-algebroid-connection}
		A \textit{parabolic $(V,\phi)$--connection} $\nabla_*$ on a parabolic bundle $E_*$ is a quasi-parabolic $(V,\phi)$--connection (see Definition \ref{def:quasi-parabolic-lie-algebroid-connection}) such that for every $j=1,\cdots,r$ and $i=1,\cdots,\ell$, the map $\text{Res}_i^j(\nabla)$ defined in \eqref{eqn:residue} satisfies
		\begin{align*}
			\Res_i^j(\nabla)\,=\, \alpha_i\, \id_{\text{Gr}_i^jE} \otimes \rho_j^V(1)\,.
		\end{align*}
	\end{definition}
	
	\smallskip
	\noindent
	For future reference, let us make an important observation regarding the sheaves $Q_j$ described above. For every reduced subdivisor $B \subseteq D$, define
	\begin{equation} \label{wbe1}
		\mathcal W_B:=\ker \big(q_B:V^*\longrightarrow \bigoplus_{D_j\subseteq B} Q_{j} \big)\,,
	\end{equation}
	where the map to each component consists of restricting $V^*$ to $D_j$ followed by $q_j:V^* \vert_{D_j} \longrightarrow Q_j$.
	
	\begin{lemma}\label{lem:Qj locally free} \label{Flemma}
		Suppose the anchor map $\phi: V\to T_X$ factors through $T_X(-\log D)$, such that $\phi:V\longrightarrow T_X(-\log D)$ is surjective. Then the following hold:
		\begin{enumerate}
			\item Each $Q_j$ is a locally free $\mc{O}_{D_j}$-module.
			\item There is a short exact sequence
			\[
			0\longrightarrow\Omega_X^1\bigl(\log(D-B)\bigr) \longrightarrow\mathcal W_B \longrightarrow K^*(-B) \longrightarrow0.
			\]
			In particular, $\mathcal W_B$ is locally free.
		\end{enumerate}
	\end{lemma}
	\begin{proof}
		Let $K:=\ker(\phi)$. Since $\phi: V\longrightarrow T_X(-\log D)$ is surjective, and both $V$ and $T_X(-\log D)$ are locally free, it follows that $K$ is also locally free. Dualizing, we obtain the following exact sequence:
		\begin{equation}
			\label{fe450}
			0\longrightarrow\Omega_X^1(\log D) \longrightarrow V^* \longrightarrow K^* \longrightarrow0.
		\end{equation}
		Going modulo $\Omega^1_X$ and using the identifications $\frac{V^*}{\Omega^1_X}=Q$ and $\frac{\Omega^1_X(\log D)}{\Omega^1_X}\simeq \bigoplus_{j=1}^r\mc{O}_{D_j}$, we get 
		\[0\longrightarrow \bigoplus_{j=1}^r\mc{O}_{D_j}\longrightarrow Q \longrightarrow K^*\longrightarrow 0\,.\]
		Fix an index $j'$. Since $K^*$ is locally free, the sequence remains exact after restriction to $D_{j'}$. Hence we get
		\[0\longrightarrow \mc{O}_{D_{j'}}\oplus \mc{T} \longrightarrow Q|_{D_{j'}}\longrightarrow K^*|_{D_{j'}}\longrightarrow 0\]
		where $\mc T=\oplus_{j\neq j'}\mc{O}_{D_j\cap D_{j'}}$ is precisely the torsion subsheaf of $\bigl(\oplus_{j=1}^r\mc{O}_{D_j}\bigr)\big|_{D_{j'}}$. Going modulo the torsion subsheaves $\mc T$ and $\Tor(Q|_{D_{j'}})$ in the last sequence, we finally get
		\begin{equation} \label{fe451}
			0\longrightarrow \mc{O}_{D_{j'}}\longrightarrow Q_{j'}\longrightarrow K^*|_{D_j'}\longrightarrow 0\,.
		\end{equation}
		Since $K^*|_{D_{j'}}$ is locally free over $D_{j'}$, it follows that $Q_{j'}$ is locally free over $D_{j'}$ as well. This proves $(1)$.
		
		For $(2)$, consider the following commutative diagram with exact rows
		\[
		\begin{tikzcd}[column sep=small]
			0 \arrow[r] &
			\Omega_X^1(\log D)
			\arrow[r] \arrow[d,"\mathrm{res}_B"'] &
			V^*
			\arrow[r] \arrow[d,"q"] &
			K^*
			\arrow[r] \arrow[d,"\mathrm{restr}_B"] &
			0 \\
			0 \arrow[r] &
			\displaystyle\bigoplus_{D_j \subset B}\mathcal O_{D_j}
			\arrow[r] &
			\displaystyle\bigoplus_{D_j \subset B}Q_{j}
			\arrow[r] &
			\displaystyle\bigoplus_{D_j \subset B}(K^*|_{D_j})
			\arrow[r] &
			0
		\end{tikzcd}
		\]
		where the top horizontal sequence is \eqref{fe450}, and the bottom horizontal sequence is obtained by taking direct sum of the sequences \eqref{fe451} over all irreducible divisors $D_j\subseteq B$.
		The map $\mathrm{res}_B$ is surjective, with kernel
		$\Omega_X^1(\log(D-B))$, while
		$\ker(\mathrm{restr}_B)=K^*(-B)$.
		The snake lemma therefore gives
		\[
		0\longrightarrow \Omega_X^1(\log(D-B)) \longrightarrow \mathcal W_B \longrightarrow K^*(-B) \longrightarrow 0.
		\]
		Both outer terms are locally free, hence so is $\mathcal W_B$.
	\end{proof}
	
	\begin{remark}\label{rem:residue for curve case}
		When $X$ is a curve, meaning $\dim X=1$, the divisor $D=\sum_{i=1}^rx_i$ is a sum of $r$ distinct closed points of $X$.  Suppose $E_*$ be a parabolic vector bundle on $X$ in the sense of Mehta and Seshadri \cite{MS80}. For each $j=1,\cdots,r$ there is a filtration 
		\[E_{x_j}=E^j_1\supset E^j_2\supset \cdots\supset E^j_{\ell_j}\supset E^j_{\ell_j+1}=0\]
		and weights $0\leq \alpha^j_1<\alpha^j_2<\cdots<\alpha^j_{\ell_j}<1$ associated to this filtration. Using this data, one can define a parabolic structure on $E$ over $D$ as in Definition \ref{def:parabolic-bundle} in the following manner.	First, collect the set of weights $\{\alpha^j_1,\alpha^j_2,\cdots,\alpha^j_{\ell_j}\}_{j=1,\cdots,r}$ together to form a single set $\Lambda$, omitting repetitions. Let $\Lambda = \{\alpha_1,\alpha_2,\cdots,\alpha_\ell\}$, where $\alpha_j<\alpha_{j+1}$ for all $j=1,\ldots,\ell$. Note that $E|_D \cong \bigoplus_{j=1}^r E_{x_j} $ as an $\mc{O}_D$-module. Define a filtration on $E|_D$ of length $\ell=|\Lambda|$ by inductively defining
		$$E^D_i := \bigoplus_{j=1}^r E^j_{\lambda_j(i)},$$ where $\lambda_j(i)$ is the largest number $m\in[0,\ell_j]$ satisfying $\alpha^j_{m}\le \alpha_i$, with $E^j_0:= E_{x_j}$ and $\alpha^j_0:= 0$.
		
		\smallskip
		This way, one constructs a parabolic structure on $E$ along $D$ with $\Lambda$ as the set of weights. One can recover the original filtrations given at each $E_{x_j}$ by taking the images of the $E^D_i$'s under the projection $E|_D \twoheadrightarrow E_{x_j}$, and picking a weight from $\Lambda$ whenever a jump occurs. It is straightforward to check that a parabolic connection on $E_*$ in the sense of \cite{ABKS26} gives rise to a parabolic connection on $E_*$ in our sense of Definition \ref{def:parabolic-lie-algebroid-connection}. 
	\end{remark}
	
	\section{Atiyah sequence for parabolic Lie algebroid connections}\label{sec:atiyah sequence}
	Let $E$ be a vector bundle on $X$. Define the sheaf $\text{Diff}^1(E,E)$ as follows: for an open set $U \subset X$, $\text{Diff}^1(E,E)(U)$ is the set of $k$-linear endomorphisms $\tau$ of $E(U)$, such that for each $f \in \mathcal{O}_X(U)$, the map $\tau_f:E(U) \rightarrow E(U)$ given by
	\[ v \mapsto \tau(fv) - f\tau(v) \]
	is $\mathcal{O}_X(U)$-linear. Note that $\tau_f$ measures the failure of $\tau$ to be $\mathcal{O}_X$-linear, in the sense that $\tau_f \equiv 0$ for all $f \in \mathcal{O}_X(U)$ if and only if $\tau$ is $\mathcal{O}_X(U)$-linear.\\
	
	\begin{definition}\label{def:atiyah bundle}
		The \textit{Atiyah bundle} of $E$ is the subsheaf $\mc{A}t(E) \subset \text{Diff}^1(E,E)$ consisting of those $\tau \in \text{Diff}^1(E,E)(U)$ such that for each $f \in \mathcal{O}_X(U)$, the endomorphism $\tau_f \in \text{End}(E(U))$ is multiplication by a section $\delta_{\tau}(f)$ of $\mathcal{O}_X(U)$:
		\[\tau_f(v) = \delta_{\tau}(f)\cdot v\,\,\,\,\forall\,v\in E(U)\,.\]
	\end{definition}
	It is easy to see that $\delta_{\tau}(f)$ is uniquely determined by $\tau$ and $f$. We claim that $\delta_\tau$ is a $k$-derivation. To see this, choose an affine open set $U$. Let $f, g \in \mathcal{O}_X(U)$ , $\tau \in H^0\bigl(U,\mc{A}t(E)\bigr)$ and $v \in H^0(U,E)$. Note that
	\begin{align*}
		\tau_{fg}(v) = \tau(fgv) - fg\tau(v) 
		&= (\tau(fgv) - f\tau(gv)) + (f\tau(gv) - fg\tau(v)) \\
		&= \tau_f(gv) + f \tau_g(v).
	\end{align*}
	It follows that 
	\[\delta_\tau(fg) \cdot v = \delta_\tau(f) \cdot gv + f \cdot \delta_\tau(g) \cdot v\,.\]
	Since $v\in H^0(U,E)$ is arbitrary, we conclude that
	\[\delta_\tau(fg) = f \cdot \delta_\tau(g) + g \cdot \delta_\tau(f) \quad \forall f,g \in \mathcal{O}_X(U).\]
	In other words, $\delta_\tau : \mathcal{O}_X(U) \rightarrow \mathcal{O}_X(U)$ is a derivation, and thus $\delta_\tau \in T_X(U)$. This leads to the following short exact sequence, called the \textit{Atiyah sequence} of $E$:
	\[ 0 \rightarrow \mc{E}nd(E) \rightarrow \mc{A}t(E) \xrightarrow{\,\,\delta\,\,} T_X \rightarrow 0\]
	where $\delta$ is defined as the map which sends $\tau$ to the derivation $\delta_\tau$ as above. The surjectivity of $\delta$ can be checked locally: choose an affine open set $U$ over which $E$ is trivial. Let $\{e_1,e_2,\cdots,e_n\}$ be a local frame for $E|_U$. A section $v\in H^0(U,E)$ can be written as $v=\sum_{i=1}^{n} g_ie_i$, where each $g_i\in \mc{O}_X(U)$. Given a section $D\in H^0(U,T_X)$, define $\tau(v):= \sum_{i=1}^{n}D(g_i)e_i$. It is then easy to see that $\delta_\tau=D$. 
	
	\noindent Now, let $(V, \phi)$ be a Lie algebroid on $X$. Let $$\mc{A}t_V(E):=\mc{A}t(E) \times_{T_X} V$$ denote the fiber product of $\mc{A}t(E)$ and $V$ over $T_X$. The Atiyah sequence then gives rise to the following diagram with exact rows:
	
	{\Small \begin{align}\label{diagram:atiyah}
			\xymatrix{0 \ar[r] & \mc{E}nd(E) \ar[r] \ar@{=}[d] & \mc{A}t_V(E)  \ar[r] \ar[d] & V \ar[r] \ar[d] ^{\phi} & 0 \\
				0 \ar[r] & \mc{E}nd(E) \ar[r] & \mc{A}t(E) \ar[r]^{\delta} & T_X \ar[r] & 0
			}
	\end{align}}

	\begin{proposition}\label{prop:atiyah-sequence}
		The exact sequence
		\[ 0 \rightarrow \mc{E}nd(E) \rightarrow \mc{A}t_V(E) \rightarrow V \rightarrow 0 \]
		admits an $\mc{O}_X$-linear splitting if and only if $E$ admits a $(V,\phi)$--connection.
	\end{proposition}
	
	\begin{proof}
		Be definition of fiber product, a splitting $V \rightarrow \mc{A}t_V(E)$ is equivalent to an $\mathcal{O}_X$-linear map $\sigma : V \rightarrow \mc{A}t(E)$ in diagram \ref{diagram:atiyah}, satisfying $\delta\circ \sigma = \phi$.
		Let $U \subseteq X$ be an open subset, and choose any $v \in H^0(U,V)$.	Let us denote $\nabla_v := \sigma(v) \in H^0\bigl(U,\mc{A}t(E)\bigr)$.
		By definition, for any $f \in \mathcal{O}_X(U)$ and $s \in H^0(U,E)$,
		{\small \begin{align*}
				\nabla_v(fs) - f\nabla_v(s) \,=&\, \delta_{\nabla_v}(f) \cdot s \,=\, (\delta\circ\sigma)(v)(f)\cdot s\\
				\implies \nabla_v(fs) - f\nabla_v(s) \,=&\, \phi(v)(f) \cdot s \\
				\Rightarrow \nabla_v(fs) - f\nabla_v(s) \,=&\, df(\phi(v)) \cdot s 
				\,=\, (\phi^* df)(v) \cdot s \\
				\Rightarrow \nabla_v(fs)\, =&\, f\nabla_v(s) + (\phi^* df)(v) \cdot s.
		\end{align*}}
		Thus, $\nabla_v$ satisfies the Leibniz rule, which implies the existence of a $k$-linear morphism $$\nabla : E \rightarrow E \otimes V^*\,,$$ which is a $(V,\phi)$--connection. More explicitly, given any $s\in H^0(U,E)$ and $w\in H^0(U,V)$, $\nabla(s)\in H^0(U, E\otimes V^*)= H^0(U,\mc{H}om(V,E))$ is the morphism given by sending $w$ to $\nabla_w(s)$.
		
		\noindent
		The converse is also straightforward.
	\end{proof}
	\subsection{Atiyah sequence for quasi-parabolic Lie algebroid connections}\label{subsection:quasi-parabolic atiyah sequence}\hfill
	\medskip
	
	Let $D = \sum_{j=1}^{r} D_j$ be a strict normal crossing divisor on $X$. Let $E_*$ be a quasi-parabolic vector bundle on $X$; see Definition \ref{def:parabolic-bundle}. Let
	$$\mc{A}t(E_*)\subset \mc{A}t(E)$$
	denote the subsheaf consisting of those first-order differential operators which preserve the quasi-parabolic filtration of $E_*$. For an open set $U\subset X$ and a section $\tau\in H^0\bigl(U,\mc{A}t(E_*)\bigr)$, let $\delta_{\tau}$ be the derivation associated to $\tau$; see Definition \ref{def:atiyah bundle}. As $\tau$ preserves the filtration of $E_*$,
	$$\tau(E(-D))\subset E(-D)\,.$$ 
	It follows that, for any $f\in H^0(U,\mc{O}_X(-D))$ and any $v\in H^0(U,E)$,
	\begin{align*}
		\tau(fv)-f\tau (v)=\delta_{\tau}(f)\cdot v \in H^0\bigl(U,E(-D)\bigr)\,.
	\end{align*}
	From this, it is easy to see that $\delta_{\tau}(f)\in H^0(U,\mc{O}_X(-D))$. Thus, $\delta_{\tau}\in H^0\bigl(U,T_X(-\log D)\bigr)$. In other words, the restriction of the map $\delta: \mc{A}t(E)\to T_X$ to $\mc{A}t(E_*)$ factors through $T_X(-\log D)$. This leads to the following:
	\begin{proposition}
		We have the following diagram, where  the horizontal sequences are exact.
		{\Small \begin{align}\label{diagram:quasi-parabolic-atiyah-sequence}
				\xymatrix{0 \ar[r] & \mc{P}ar\mc{E}nd(E_*) \ar[r] \ar@{^{(}->}[d] & \mc{A}t(E_*) \ar[r]^(.4){\delta} \ar@{^{(}->}[d] & T_X(-\log D) \ar[r] \ar@{^{(}->}[d] & 0 \\
					0 \ar[r] & \mc{E}nd(E) \ar[r] & \mc{A}t(E) \ar[r]^{\delta} & T_X \ar[r] & 0
				}
		\end{align}}
	\end{proposition}
	Next, suppose $\nabla: E_*\to E_*\otimes V^*$ be a quasi-parabolic $(V,\phi)$--connection. By Proposition \ref{prop:quasi-parabolic-connection}, the anchor map $\phi: V\to T_X$ factors through the subsheaf $T_X(-\log D)$. Let 
	$$\mc{A}t_V(E_*):=\mc{A}t(E_*) \times_{T_X(-\log D)} V$$ denote the fiber product. Diagram \ref{diagram:quasi-parabolic-atiyah-sequence} then gives rise to the following diagram with exact rows:
	{\Small \begin{align}
			\xymatrix{0 \ar[r] & \mc{P}ar\mc{E}nd(E_*) \ar[r] \ar@{=}[d] & \mc{A}t_V(E_*)  \ar[r] \ar[d] & V \ar[r] \ar[d] ^{\phi} & 0 \\
				0 \ar[r] & \mc{P}ar\mc{E}nd(E_*) \ar[r] & \mc{A}t(E_*) \ar[r]^(.4){\delta} & T_X(-\log D) \ar[r] & 0
			}
	\end{align}}

	\noindent
	The proof of the following proposition is similar to Proposition \ref{prop:atiyah-sequence}.
	\begin{proposition}\label{prop:quasi-parabolic atiyah sequence}
		A quasi-parabolic $(V,\phi)$--connection on $E_*$ is equivalent to an $\mathcal O_X$-linear splitting of the exact sequence
		\[0\longrightarrow 
		\mc{P}ar\mc{E}nd(E_*)\longrightarrow  \mc{A}t_V(E_*)	 \longrightarrow V \longrightarrow 0\,.\]
	\end{proposition}

	\medskip
	\subsection{Atiyah sequence for parabolic Lie algebroid connections}\hfill
	\medskip 
	
	Fix a Lie algebroid $(V, \phi)$ on $X$.  Suppose the anchor map $\phi:V\to T_X$ factors through the subsheaf $T_X(-\log D)\subset T_X$. (this assumption is taken to ensure that residue map from \S~\ref{section:parabolic bundle and lie algebroid connection} makes sense). As before, let $Q := \coker(\phi^*)$, and $q:V^* \to Q$ denote the projection. Let $\Tor(Q|_D)\subset Q|_D$ denote the torsion subsheaf; see \S~\ref{subsection:torsion-sheaf}. Denote 
	{\small	$$Q_D := \frac{Q|_D}{\Tor(Q|_D)}\,.$$} Also, let $\widetilde{q}: V^*\longrightarrow Q_D$  denote the composition $V^*\xrightarrow{\,\,\,\,\,\,q\,\,\,\,\,\,} Q \longrightarrow Q_D$.
	Let 
	\[
	\mathcal P_{E_*}:=\mc{P}ar\mc{E}nd(E_*)
	\]
	denote the sheaf of parabolic endomorphisms of $E_*$. Let $$\mathcal{SP}ar\mathcal{H}om\bigl(E_*, E_* \otimes Q_D\bigr)\subset \mathcal{P}ar\mc{H}om\bigl(E_*,E_*\otimes Q_D\bigr)$$
	denote the subsheaf of strongly parabolic morphisms from $E_*$ to $E_*\otimes Q_D$; see \cite[page 140]{Yok95}. Define 
	{\small \begin{align}\label{eq:tau}
			\tau:\mc{P}_{E_*}\otimes V^* \longrightarrow \dfrac{\mathcal{P}ar\mc{H}om\bigl(E_*,E_*\otimes Q_D\bigr)}{\mathcal{SP}ar\mathcal{H}om\bigl(E_*, E_* \otimes Q_D\bigr)}
	\end{align}}
	as the following composition of maps: {\small $$\mc{P}ar\mc{H}om(E_*, E_*\otimes V^*) \xrightarrow{\,\,\,\,\,\,(\id\otimes \widetilde{q})\,\,\,\,\,\,} \mathcal{P}ar\mc{H}om\bigl(E_*,E_*\otimes Q_D\bigr)\longrightarrow \dfrac{\mathcal{P}ar\mc{H}om\bigl(E_*,E_*\otimes Q_D\bigr)}{\mathcal{SP}ar\mathcal{H}om\bigl(E_*, E_* \otimes Q_D\bigr)}.$$}
	
	\noindent
	Next, recall from \S~\ref{section:parabolic bundle and lie algebroid connection} that $\text{Gr}^j_iE=\Bigl(\frac{F_iE}{F_{i+1}E}\Bigr)\Big|_{D_j}$ , and $Q_j:=\frac{Q|_{D_j}}{\Tor(Q|_{D_j})}$ for $j=1,\cdots,r$. 
	Set
	{\small \[
		\mathcal R_{E_*}
		:=
		\bigoplus_{j=1}^r\bigoplus_{i=1}^\ell
		\mathcal Hom_{\mathcal O_{D_j}}
		\bigl(\text{Gr}^j_iE, \text{Gr}^j_iE\otimes Q_j\bigr).
		\]}
	There is a natural morphism
	\begin{align}\label{eqn:delta}
		\delta_X:\mathcal P_{E_*}\otimes V^*\longrightarrow\mathcal R_{E_*}
	\end{align}
	which sends a parabolic morphism $\psi_*:E_*\to E_*\otimes V^*$ to its induced $Q_j$-valued homomorphisms on the graded pieces. 
	\begin{proposition}\label{prop:kernel-identification}
		We have $\ker(\tau)=\ker(\delta_X)$, where $\tau$ and $\delta_X$ are as in \eqref{eq:tau} and \eqref{eqn:delta} respectively.
	\end{proposition}
	\begin{proof}
		For any open subset $U\subset X$, let $Q_{D\cap U}:= \frac{Q|_{D\cap U}}{\Tor(Q|_{D\cap U})}$. We note that
		{\small \begin{align}\label{t}
				Q_{D\cap U} = \frac{Q|_{D\cap U}}{\Tor(Q|_{D\cap U})}&\underset{\text{Lemma}\,\ref{lem:modulo-tor-injection}}{\xhookrightarrow{\,\,\,\qquad\qquad}}\bigoplus_{j=1}^r\frac{Q|_{D_j\cap U}}{\Tor(Q|_{D_j\cap U})}\nonumber\\
				&\underset{\text{Lemma}\,\ref{lem:tor-open}}{=}\bigoplus_j \frac{(Q|_{D_j})|_{D_j\cap U}}{\Tor((Q|_{D_j})|_{D_j\cap U})}\nonumber\\
				&\underset{\text{Lemma}\,\ref{lem:tor-open}}{\cong} \bigoplus_j\Bigl(\frac{Q|_{D_j}}{\Tor(Q|_{D_j})}\Bigr)\big|_{D_j\cap U} \nonumber\\
				&= \bigoplus_{j=1}^rQ_j|_{D_j\cap U}\,.			
		\end{align}}
		Since $\frac{F_i E}{F_{i+1} E}$ is a locally free $\mc{O}_D$-module for each $i=1,\cdots,\ell$, tensoring both sides of \eqref{t} by $\frac{F_i E}{F_{i+1} E}\Big|_U$ and using $\frac{F_i E}{F_{i+1} E}\cong \frac{F_i E}{F_{i+1} E} \otimes \mathcal{O}_D$ we get
		{\small \begin{align}
				\frac{F_i E}{F_{i+1} E}\Big|_U\otimes Q_{D\cap U} \xhookrightarrow{\qquad}& \bigoplus_{j=1}^{r} \Bigl({\dfrac{F_i E}{F_{i+1} E}\Big|_U \otimes Q_j|_{D_j\cap U}}\Bigr)\nonumber\\
				=& \bigoplus_{j=1}^{r} \text{Gr}^j_iE\big|_{D_j\cap U} \otimes Q_j|_{D_j\cap U}
		\end{align}}
		Let $\psi_*\in H^0\bigl(U, \mc{P}_{E_*}\otimes V^*\bigr)$. For each $i=1,\cdots,\ell$, consider the induced map 
		{\small $$\overline{\psi}_i|_U: \frac{F_iE}{F_{i+1}E}\Big|_U\longrightarrow \frac{F_iE}{F_{i+1}E}\Big|_U \otimes V^*|_U$$}
		and consider the composition
		{\small $$(\id\otimes \tilde{q})|_U\circ\overline{\psi}_i|_U: \frac{F_iE}{F_{i+1}E}\Big|_U\longrightarrow \frac{F_iE}{F_{i+1}E}\Big|_U\otimes Q_{D\cap U}\,.$$} 
		This way, we obtain a commutative diagram
		{\small \begin{align}\label{diagram22}
				\xymatrix{
					\frac{F_iE}{F_{i+1}E}\big|_U \ar[rrr]^{(\id\otimes \tilde{q})|_U\,\circ\, \overline{\psi}_i|_U} \ar[d]&&& \frac{F_iE}{F_{i+1}E}\big|_U\otimes Q_{D\cap U} \ar@{^{(}->}[d]\\
					\oplus_{j=1}^r\text{Gr}^j_iE\big|_{D_j\cap U} \ar[rrr]^(.45){\delta_X(\psi_*)|_U} &&& \oplus_{j=1}^r\text{Gr}^j_iE\big|_{D_j\cap U}\otimes Q_j|_{D_j\cap U}
				}
		\end{align}}
		
		\medskip
		\noindent
		$\bullet\,\,\underline{\ker(\delta_X)\subset \ker(\tau)}$: \,\, If $\psi_*\in \ker(\delta_X)$, we get $\delta_X(\psi_*)|_U = 0$ for all $i=1,\cdots,\ell$. It follows from diagram \ref{diagram22} that $(\id\otimes \tilde{q})|_U\,\circ\, \overline{\psi}_i|_U = 0$ for all $i=1,\cdots,\ell$. 
		Consider the following induced map
		{\small\begin{align}\label{eq:map-on-parhom 22}
				\tilde{q}^* : \mathcal{P}ar\mathcal{H}om(E_*, E_* \otimes V^*) &\longrightarrow \mathcal{P}ar\mathcal{H}om\bigl(E_*, E_* \otimes Q_D\bigr)\\
				\varphi_*&\mapsto (\id_{E_*}\otimes\tilde{q})\circ\varphi_*\nonumber
		\end{align}}
		To show that $\tau(\psi_*|_U)=0$, it is enough to show  $$\tilde{q}^*(\psi_*|_U) \in H^0\bigl(U,\,\mathcal{SP}ar\mathcal{H}om\bigl(E_*, E_* \otimes Q_D\bigr)\bigr)\subset H^0\bigl(U,\,\mathcal{P}ar\mathcal{H}om\bigl(E_*, E_* \otimes Q_D\bigr)\bigr)\,.$$
		For ease of notation, let us only show it at the global level; the case for any open set $U\subset X$ can be handled in exactly similar way. Consider the following diagram:
		{\small\begin{align*}
				\xymatrix{
					& F_iE \ar[r] \ar[d]_{(\id\otimes\tilde{q})\,\circ\,\psi_i} & \frac{F_iE}{F_{i+1}E} \ar[d]_{(\id\otimes \tilde{q})\,\circ\,\overline{\psi}_i} &\\
					F_{i+1}E\otimes Q_D\ar[r] & F_iE\otimes Q_D \ar[r]& \frac{F_iE}{F_{i+1}E}\otimes Q_D \ar[r] & 0
				}
		\end{align*}}
		Since $(\id\otimes\tilde{q})\circ\overline{\psi}_i=0$, it follows that the image of the map  $(\id\otimes\tilde{q})\circ\psi_i: F_iE\longrightarrow F_iE\otimes Q_D$ lands inside the image of $(F_{i+1}E \otimes Q_D)$. 
		In other words, $			\tilde{q}^*(\psi_*)=(\id\otimes\tilde{q})\circ\psi_*$ is a section of $\mathcal{SP}ar\mathcal{H}om\bigl(E_*, E_* \otimes Q_D\bigr)$.\\

		\noindent
		$\bullet\,\,\underline{\ker(\delta_X)\supset \ker(\tau)}$: Let $\psi_*\in\ker(\tau)$. For each $i=1,\cdots,\ell$ and $j=1,\cdots,r$, we have a commutative diagram with surjective vertical arrows:
		{\small \begin{align*}
				\xymatrix{
					\frac{F_iE}{F_{i+1}E}\big|_U \ar[rrr]^(.45){(\id\otimes \tilde{q})|_U\,\circ\, \overline{\psi}_i|_U} \ar@{->>}[d]&&& \frac{F_iE}{F_{i+1}E}\big|_U\otimes Q_{D\cap U} \ar@{->>}[d]\\
					\text{Gr}^j_iE\big|_{D_j\cap U} \ar[rrr]^(.45){\bigl(\delta_X(\psi_*)|_U\bigr)\big|_{i,j}} &&& \text{Gr}^j_iE\big|_{D_j\cap U}\otimes Q_j|_{D_j\cap U}
				}
		\end{align*}}
		Retracing the above argument we get $(\id\otimes \tilde{q})|_U\,\circ\, \overline{\psi}_i|_U=0$. This 
		immediately implies that each component $\bigl(\delta_X(\psi_*)|_U\bigr)\big|_{i,j}$ of $\delta_X(\psi_*)|_U$ is the zero map as well. Thus, $\psi_*\in \ker(\delta_X)$.
	\end{proof}
	Given a parabolic bundle $E_*$ on $X$ and any open set $U\subset X$, the restriction $E|_U$ gets an induced parabolic structure by restricting the quasi-parabolic structure of $E_*$ to $U$ and fixing the same set of weights as $E_*$. The resulting parabolic bundle on $U$ shall be denoted by $E_*|_U$.
	\begin{definition}
		Let $E_*$ be a parabolic bundle on $X$ with parabolic structure along $D=\sum_{j=1}^{r}D_j$ given by a  filtration 
		$$E = F_1 E \supset F_2 E \supset \dots \supset F_{\ell} E \supset F_{\ell+1} E = E(-D)$$
		and weights $0\le \alpha_1<\ldots<\alpha_{\ell}<1$. Let $U\subset X$ be an open subset. A \textit{generalized parabolic $(V,\phi)$--connection on $E_*|_U$} is a pair $(\nabla_*,w)$, where $w\in \mc{O}_X(U)$ and $\nabla_* : E|_U\longrightarrow E_*|_U\otimes V^*|_U$ is a $k$-linear morphism which preserves the quasi-parabolic structure of $E_*|{_U}$ and satisfies
		$$\nabla(fs) = f\nabla(s)+ w\cdot s\otimes \phi^*(df)$$ for locally defined functions $f$ on $U$ and locally defined sections $s$ of $E|_U$, and moreover  for every $j=1,\cdots,r$ and $i=1,\cdots,\ell$, the map $\Res_i^j(\nabla)$ from \eqref{eqn:residue} satisfies
		\begin{align*}
			\Res_i^j(\nabla)\,=\, \alpha_i\, \id_{\text{Gr}_i^jE} \otimes \,w\cdot\rho_j^V(1)\,.
		\end{align*}
	\end{definition}
	Let $\mc{C}_{E_*,V}$ denote the sheaf of generalized parabolic $(V,\phi)$--connections on $E_*$. The projection $(\nabla,w)\mapsto w$ defines an $\mc O_X$-linear morphism $\mc{C}_{E_*,V}\longrightarrow \mc O_X$, which is easily seen to be surjective.	\begin{proposition}\label{prop:parabolic-atiyah}
		Let $E_*$ be a parabolic vector bundle on $X$. Let $\mathcal{C}_{E_*, V}$ denote the sheaf of generalized parabolic $(V,\phi)$--connections on $E_*$. Let  $\mathcal{F}_{E_*} =\ker(\tau)$, where $\tau$ is the map \eqref{eq:tau}. Then $\mathcal{C}_{E_*, V}$ fits in a short exact sequence 
		$$ 0 \longrightarrow \mathcal{F}_{E_*} \longrightarrow \mathcal{C}_{E_*, V} \longrightarrow \mathcal{O}_X \longrightarrow 0 $$ 
		
	\end{proposition}
	\begin{proof}
		If $(\nabla^U_*, w_U)$ is a generalized parabolic $(V,\phi)$--connection on an open set $U$ such that $w_U = 0$, then $\nabla^U_*$ is $\mathcal{O}_U$-linear. Hence $\nabla^U_*$ is a section of $\mathcal{P}ar\mathcal{H}om(E_*|_U, (E_* \otimes V^*)|_U)$. Since $w_U = 0$, the residue maps $\Res_i^j(\nabla^U) : \text{Gr}^{j}_{i}(E|_U) \longrightarrow\text{Gr}^{j}_{i}(E|_U)\otimes Q_j|_U$ from \eqref{eqn:residue} must also be zero for each $i=1,\cdots,\ell$ and $j=1,\cdots,r$ by definition. 
		
		\noindent
		Recall the map $\delta_X$ from \eqref{eqn:delta}. Since we have $$\delta_X(\nabla_*) =\bigoplus_{i,j}\text{Res}^j_i(\nabla_*)\,,$$ 
		it follows immediately that $\delta_*\in \ker(\delta_X)=\ker(\tau)$ using Proposition \ref{prop:kernel-identification}.
		
		\noindent
		Conversely, for an open set $U\subset X$ if $\nabla_* \in H^0(U,\mathcal{F}_{E_*})$, then $\nabla_*$ is a priori an $\mathcal{O}_U$-linear map from $E_*|_U$ to $E_{*}|_U\otimes V^*|_U$, meaning a generalized quasi-parabolic $(V,\phi)$--connection of weight 0 on $U$. Also, its residues are zero by definition of $\mathcal{F}_{E_*}$, so it is in fact a parabolic $(V,\phi)$--connection of weight 0.
	\end{proof}

	\begin{remark}
		Let us reconcile our description of parabolic Atiyah sequence with the one given in \cite[Lemma 3.5]{ABKS26} over curves. When $\dim X=1$, $D$ consists of finitely many distinct points on $X$. Moreover,  $T_X(-\log D) = T_X(-D)$. As the anchor map $\phi: V \to T_X$ factors through $T_X(-D)$, it follows that for each $x\in \mathrm{Supp}(D)$ the map $\phi_x:V_x\to T_X(D)_x$ is the zero map at the fiber over $x$. Thus, $q_x: V^*_x\to Q_x$ is an isomorphism for all $x\in \mathrm{Supp}(D)$. Also,  
		\begin{align}\label{e1}
			Q|_D = \bigoplus_{x\in \mathrm{Supp}(D)}Q_x=\bigoplus_{x\in \mathrm{Supp}(D)}V^*_x\,,
		\end{align}
		which is a direct sum of vector spaces. It follows that $\Tor(Q|_D)=0$. Thus, recalling $Q_D := \frac{Q|_D}{\Tor(Q|_D)}$, 
		{\small \[\mathcal{P}ar\mathcal{H}om\bigl(E_*, E_* \otimes Q_D\bigr) = \mathcal{P}ar\mathcal{H}om\bigl(E_*, E_* \otimes Q|_D\bigr)\]}
		and the map \eqref{eq:map-on-parhom 22} reduces to 
		{\small\[\mathcal{P}ar\mathcal{H}om\Bigl(E_*, E_* \otimes V^*\Bigr)\longrightarrow\mathcal{P}ar\mathcal{H}om\Bigl(E_*, E_* \otimes Q|_D\Bigr),\,\,\,\text{where}\,\,\,Q|_D = \bigoplus_{x\in \mathrm{Supp}(D)}V^*_x\,.\]}
		Thus, when $X$ is a curve, the sheaf $\mc{F}_{E_*}$ in Proposition \ref{prop:parabolic-atiyah} coincides with\, $\mathcal{SP}ar\mathcal{H}om\bigl(E_*, E_* \otimes V^*\bigr)$, which agrees with the description given in \cite[Lemma 3.5]{ABKS26}.
	\end{remark}
	
	\medskip
	
	\subsection{Local freeness of the sheaves
		$\mathcal P_{E_*}$ and $\mathcal F_{E_*}$}\hfill\\
	
	We now prove that
	$\mathcal P_{E_*}:=\mc{P}ar\mc{E}nd(E_*)$
	and $\mathcal F_{E_*}=\ker(\delta_X)$ are locally free. By \cite[Section 3, p. 14]{Yok95}, a locally free parabolic sheaf $E_*$ on $X$ is locally written as a direct sum of parabolic line bundles. In other words $E_*$ is locally abelian. Thus, every point of $X$ has
	a Zariski neighborhood $U$ on which
	\begin{equation}\label{parasplit}
		E_*|_U \simeq \bigoplus_{a=1}^n L_{a,*},
	\end{equation}
	where each $L_{a,*}$ is a parabolic line bundle;
	see \cite[Definition 2.2]{IS07derham}.
	In the local calculations below, restrictions to $U$
	are understood.
	
	Let $\alpha_{j,a}$ be the weight of $L_{a,*}$ along
	$D_j$. For each pair $(a,b)$, put
	\begin{equation} \label{keynotn}
		\mathcal L_{ab}:=L_a\otimes L_b^\vee,
		\qquad
		A_{ab}:=\sum_{\alpha_{j,a}<\alpha_{j,b}}D_j,
		\qquad
		B_{ab}:=\sum_{\alpha_{j,a}=\alpha_{j,b}}D_j. 
	\end{equation}
	Thus $A_{ab}$ and $B_{ab}$ are reduced divisors
	with no common irreducible component.
	
	\begin{proposition}\label{parendfree}
		The sheaf $\mathcal P_{E_*}$ is locally free
		of rank $n^2$.
	\end{proposition}
	
	\begin{proof}
		A homomorphism $L_b\to L_a$ preserves the parabolic
		filtrations if and only if it vanishes along every
		$D_j$ for which $\alpha_{j,a}<\alpha_{j,b}$.
		Consequently,
		\[
		\mc{P}ar\mc{H}om(L_{b,*},L_{a,*})
		\simeq \mathcal L_{ab}(-A_{ab}).
		\]
		The local splitting \eqref{parasplit} therefore gives
		\[
		\mathcal P_{E_*}|_U
		\simeq
		\bigoplus_{a,b=1}^n
		\mathcal L_{ab}(-A_{ab}).
		\]
		Each summand is a line bundle, proving the assertion.
	\end{proof}
	
	For the following theorem, assume that the anchor
	map factors as a surjection
	\[
	\phi:V\longrightarrow T_X(-\log D).
	\]
	For each reduced subdivisor $B\subseteq D$, recall from \eqref{wbe1}
	\[
	\mathcal W_B
	:=
	\ker\Bigl(
	V^*
	\xrightarrow{q_B}
	\bigoplus_{D_j\subseteq B}Q_j
	\Bigr).
	\]
	By Lemma \ref{Flemma}, $\mathcal W_B$ is locally free.
	Moreover, its inclusion into $V^*$ is an isomorphism
	on $X\setminus B$.

	Recall the natural homomorphism from \eqref{eqn:delta}:
	\begin{equation}
		\delta_X:\mathcal P_{E_*}\otimes V^*\longrightarrow\mathcal R_{E_*}:=\bigoplus_{j=1}^r\bigoplus_{i=1}^\ell \mathcal Hom_{\mathcal O_{D_j}} \bigl(\text{Gr}^j_iE, \text{Gr}^j_iE\otimes Q_j\bigr),
	\end{equation}
	which sends a parabolic morphism $\theta_*:E_*\to E_*\otimes V^*$ to its induced $Q_j$-valued homomorphisms on the graded pieces. For each real number $\beta$ in $[0, 1]$, consider
	\begin{equation} \label{splitgrading}
		F^j_{\geq\beta}=\bigoplus_{\alpha_{j,c}\geq\beta}L_c|_{D_j}, \qquad F^j_{>\beta} = \bigoplus_{\alpha_{j,c}>\beta}L_c|_{D_j}, \qquad \operatorname{Gr}^j_\beta(E_*)=F^j_{\geq\beta}/F^j_{>\beta} \simeq \bigoplus_{\alpha_{j,c}=\beta}L_c|_{D_j}.
	\end{equation}
	In the above notation, if $\alpha_i^j$ is the weight attached to the $i$-th graded piece along $D_j$, then we have
	\[
	\operatorname{Gr}_j^{\alpha_i^j}(E_*)=\operatorname{Gr}_i^jE=\big(\frac{F_iE}{F_{i+1}E}\big) \vert_{D_j}.
	\]

	\begin{theorem}\label{lfthm}
		The sheaf $\mathcal F_{E_*}=\ker (\delta_X)$ is locally free
		of rank $n^2\operatorname{rk}V$.
	\end{theorem}
	
	\begin{proof}
		Work on a neighborhood $U$ with the splitting
		\eqref{parasplit}. A local section of
		$\mathcal P_X\otimes V^*$ is represented by entries
		\[
		\theta_{ab}
		\in
		\mathcal L_{ab}(-A_{ab})\otimes V^*.
		\]
		
		Fix a component $D_j$. If
		$\alpha_{j,a}<\alpha_{j,b}$, then
		$\theta_{ab}|_{D_j}=0$. If
		$\alpha_{j,a}>\alpha_{j,b}$, its image lies in the
		part of the target filtration of weight strictly
		greater than $\alpha_{j,b}$, that is, in $L_a|_{D_j}\subseteq F_j^{>\alpha_{j,b}}$. Consequently, its induced map on
		the associated graded $\operatorname{Gr}_j^{\alpha_{j,b}}(E_*)=F_j^{ \ge \alpha_{j,b}}/F_j^{>\alpha_{j,b}}$ is zero.
		
		Thus only the components $D_j\subseteq B_{ab}$
		impose an additional condition. Along such a
		component, the two line summands occur in the same
		graded piece, and the condition is that the following composition of maps
		\[
		L_b|_{D_j} \xrightarrow{\theta_{ab}|_{D_j}} L_a|_{D_j}\otimes V^*|_{D_j} \xrightarrow{\operatorname{id}\otimes q_j} L_a|_{D_j}\otimes Q_{j}
		\]
		is zero. By the definition of $\mathcal W_{B_{ab}}$, these
		conditions are equivalent to
		\[
		\theta_{ab}
		\in
		\mathcal L_{ab}\otimes\mathcal W_{B_{ab}}.
		\]
		
		Let $\mathcal F_{ab}$ denote the sheaf of $(a, b)$-component of $\mc F$.
		We have therefore shown that
		\[
		\mathcal F_{ab}
		=
		\mathcal L_{ab}\otimes
		\left(
		V^*(-A_{ab})\cap\mathcal W_{B_{ab}}
		\right),
		\]
		where the intersection is taken inside $V^*$.
		
		Put $A=A_{ab}$ and $B=B_{ab}$. We claim that
		\[
		V^*(-A)\cap\mathcal W_B
		=
		\mathcal W_B(-A).
		\]
		The assertion is immediate if $A=0$. Otherwise,
		consider the restriction map
		\begin{equation} \label{preinj}
			\mathcal W_B|_A\longrightarrow V^*|_A.
		\end{equation}
		It is an isomorphism on $A\setminus B$, which is
		dense in every irreducible component of $A$.
		Since $A$ is reduced and $\mathcal W_B|_A$ is
		locally free, this map is injective: a section
		of its kernel vanishes on that dense open subset
		and hence vanishes identically.
		
		A section in $V^*(-A)\cap\mathcal W_B$ has zero
		image in $V^*|_A$. By the preceding injectivity \eqref{preinj},
		restriction of a section in $V^*(-A)\cap\mathcal W_B$ to $\mathcal W_B|_A$ is zero,
		so it belongs to $\mathcal W_B(-A)$.
		The reverse inclusion is immediate, proving
		the claim.
		
		It follows that
		\[
		\mathcal F_{ab}
		=
		\mathcal L_{ab}(-A_{ab})
		\otimes\mathcal W_{B_{ab}}.
		\]
		The conditions on the graded maps apply
		independently to each matrix entry. Hence
		\[
		\mathcal F_{E_*}|_U
		\simeq
		\bigoplus_{a,b=1}^n
		\mathcal L_{ab}(-A_{ab})
		\otimes\mathcal W_{B_{ab}}.
		\]
		Every summand is locally free. Since
		$\mathcal W_B$ agrees with $V^*$ away from $B$,
		it has rank $\operatorname{rk}V$. Therefore
		$\mathcal F_{E_*}$ is locally free of rank
		$n^2\operatorname{rk}V$.
	\end{proof}
	
	\section{A criterion for existence of Lie algebroid connections}\label{sec:criterion for existence}
	Let $X$ be a smooth projective variety over $k$ with $\dim X\ge 3$. Let $D=\sum_{j=1}^{r} D_j$ be a strict normal crossing divisor on $X$. Let $L:= \mc{O}_X(1)$ be a very ample line bundle. For each $n\ge 1$, by Bertini's theorem, there exists a general hypersurface $X_n\in|L^{\otimes n}|$ satisfying the following conditions:
	\begin{enumerate}[(i)]
		\item $X_n$ is smooth and irreducible,\label{f1}
		\item $X_n$ intersects every component $D_j$ of $D$ for each $j=1,\cdots,r$, and the restriction $$D_n:= D\cap X_n$$ is again a strict normal crossing divisor on $X_n$ with (smooth) irreducible components $D_{n,j}:= D_j\cap X_n.$ Here, note that the condition $\dim X\ge 3$ implies $\dim D_j\ge 2$, which ensures irreducibility of $D_{n,j}$ for a general $X_n$. \label{f2}
	\end{enumerate}
	Let $E_*$ be a parabolic vector bundle on $X$ with parabolic structure over $D$. Consider the parabolic filtration 	
	\begin{align}\label{eq:parabolic-filtration}
		E = &F_1 E \supset F_2 E \supset \dots \supset F_{\ell} E \supset F_{\ell+1} E = E(-D)\\
		0\,\leq\,&\,\alpha_1\,<\,\alpha_2\,<\,\cdots\cdots\,<\alpha_{\ell}\,<\,1\,.\nonumber
	\end{align}
	Let us denote $E\big|_n := E\big|_{X_n}$, where $E$ is the underlying vector bundle of $E_*$. We would like to induce a parabolic structure on $E\big|_n$ over $D_n$. This is ensured by the following lemma:
	\begin{lemma}\label{lem:restriction}
		Let $X$ be a smooth projective variety with a very ample line bundle $L$, and $D = \sum_{j=1}^r D_j$ be a strict normal crossing divisor on $X$ with irreducible components $D_j$. Let $E_*$ be a parabolic vector bundle on $X$ with parabolic structure over $D$, given by a strict filtration of coherent subsheaves
		$$E = F_1 E \supset F_2 E \supset \dots \supset F_{\ell} E \supset F_{\ell+1} E = E(-D)$$
		whose successive quotients $W_i := F_iE/F_{i+1}E$ $(1\le i\le \ell)$ are locally free $\mathcal{O}_D$-modules, and weights $0 \le \alpha_1 < \alpha_2 < \dots < \alpha_\ell < 1$. For a general member $Y\in|L|$, 
		define a filtration on the restricted vector bundle $E\vert{}_Y$ by $$F_i(E\vert{}_Y) := \operatorname{Im}\bigl((F_i E)\vert{}_Y \to E\vert{}_Y\bigr)\,\,\,\text{for}\,\,\, i=1,\cdots,\ell\,.$$ 
		This equips $E\vert{}_Y$ with a parabolic structure over $Y\cap D$ of same length $\ell$, and with the same weights $\alpha_i$.
	\end{lemma}
	\begin{proof}
		One can choose a general member $Y\in|L|$ such that $Y$ is a smooth hypersurface $X$ meeting every component $D_j$ of $D$, and such that the scheme-theoretic intersection $H := Y \cap D$ is a strict normal crossing divisor on $Y$. To prove our claim, it is enough to check the following statements:
		\begin{enumerate}[(1)]
			\item  $F_i(E\vert{}_Y)$ is canonically isomorphic to $(F_i E)\vert{}_Y$, and the inclusion $F_i (E\vert{}_Y)\supset F_{i+1} (E\vert{}_Y)$ is strict for all $i=1,\cdots,\ell$.
			\item The final term  $F_{\ell+1}(E|_Y)$ is isomorphic to $E\vert{}_Y(-H)$, where $H:= Y\cap D$.
			\item The successive quotients are locally free $\mathcal{O}_H$-modules.
		\end{enumerate}
		
		\noindent
		We aim to establish the statements above. Since $X$ is smooth, it can be covered by affine open subsets $U$ such that $D \cap U = V(f)$ and $Y \cap U = V(g)$ and  for some $f,g \in \mathcal{O}_X(U)$.
		
		Since $H$ is a divisor on $Y$, no irreducible component of $Y$ is contained in $D$; otherwise it would be contained in $H$, which will contradict that $H$ is a divisor in $Y$. It follows that no $D_j$ is contained in $Y$, as $\dim D_j = \dim Y$, as otherwise $D_j$ would be an irreducible component of $Y$ contained in $D$. This implies the following:
		\begin{enumerate}[(a)]
			\item $f\vert{}_Y$ is a non-zero-divisor on $\mathcal{O}_Y$, because the local rings of $Y$ are domains and $f$ does not vanish identically on any component of $Y$.
			\item $g|_D$ is a non-zero-divisor on $\mathcal{O}_D$. Indeed, $\mathcal{O}_D$ is Cohen--Macaulay, hence has no embedded associated primes, so every zero-divisor of $\mathcal{O}_{D,q}$ lies in a minimal prime, i.e.\ vanishes on some component $D_j$ near $q$. If $g|_D$ were a zero-divisor, it would vanish on an open subset of such a $D_j$, hence on all of $D_j$ by irreducibility, giving $D_j \subset Y$, a contradiction.
		\end{enumerate}
		
		\noindent
		\textit{Proof of (1).} Recall that $W_i := F_iE/F_{i+1}E$. We compute $\mathrm{Tor}_1^{\mathcal{O}_X}(W_i, \mathcal{O}_Y)$ using the locally free resolution of $\mathcal{O}_Y$:
		$$0 \to \mathcal{O}_X(-Y) \to \mathcal{O}_X \to \mathcal{O}_Y \to 0\,.$$
		Tensoring with $W_i$ and using $\mathrm{Tor}_1^{\mathcal{O}_X}(W_i, \mathcal{O}_X) = 0$ yields the exact sequence
		$$0 \to \mathrm{Tor}_1^{\mathcal{O}_X}(W_i, \mathcal{O}_Y) \to W_i(-Y) \to W_i \to W_i\vert{}_Y \to 0\,,$$
		so $\mathrm{Tor}_1^{\mathcal{O}_X}(W_i, \mathcal{O}_Y)$ is the kernel of $W_i(-Y) \to W_i$, and it suffices to show that this map is injective. Take $U$ as above, small enough so that $W_i\vert{}_U \cong \mathcal{O}^{\oplus m_i}_{D\cap U}$ for some $m_i$. Since $\mathcal{O}_X(-Y)\vert{}_U = g\,\mathcal{O}_U$ is free with generator $g$, on $U$ the map $W_i(-Y) \to W_i$ is identified with multiplication by $g$:
		$$\mathcal{O}^{\oplus m_i}_{D\cap U} \xrightarrow{\,\,\,\times g\,\,\,} \mathcal{O}^{\oplus m_i}_{D\cap U}\,,$$
		which is injective by (b). Hence $\mathrm{Tor}_1^{\mathcal{O}_X}(W_i, \mathcal{O}_Y) = 0$, and tensoring the short exact sequence
		$$0 \to F_{i+1} E \to F_i E \to W_i \to 0$$
		with $\mathcal{O}_Y$ gives the exact sequence
		\begin{align}\label{eq:restr-ses}
			0 \to (F_{i+1} E)\vert{}_Y \to (F_i E)\vert{}_Y \to W_i\vert{}_Y \to 0\,.
		\end{align}
		Since $(F_1E)\vert{}_Y = E\vert{}_Y$ and the natural map $(F_{i+1}E)\vert{}_Y \to E\vert{}_Y$ factors as $(F_{i+1}E)\vert{}_Y \to (F_iE)\vert{}_Y \to E\vert{}_Y$, induction on $i$ shows that $(F_i E)\vert{}_Y \to E\vert{}_Y$ is injective for all $i$. Consequently, the image filtration is canonically isomorphic to the restricted filtration:
		\begin{align}\label{3}
			F_i(E\vert{}_Y) \cong (F_i E)\vert{}_Y\,,
		\end{align}
		and $E\vert{}_Y = F_1(E\vert{}_Y) \supset F_2(E\vert{}_Y) \supset \dots \supset F_{\ell+1}(E\vert{}_Y)$ is a chain of strict inclusions. Indeed, by \eqref{eq:restr-ses} it suffices to show that $W_i\vert{}_Y \neq 0$ for each $i$. As $W_i$ is locally free over $\mathcal{O}_D$, its rank is locally constant, so $\operatorname{Supp}(W_i)$ is a union of connected components of $D$; since $W_i \neq 0$, it contains some $D_j$. By hypothesis $Y$ meets $D_j$, and $W_i$ has positive rank at every point of $Y \cap D_j$, whence $W_i\vert{}_Y \neq 0$.
		\smallskip
		
		\noindent
		\textit{Proof of (2).} Let $j \colon \mathcal{O}_X(-D) \hookrightarrow \mathcal{O}_X$ be the inclusion. Under $E(-D) = E \otimes_{\mathcal{O}_X} \mathcal{O}_X(-D)$, the inclusion $F_{\ell+1}E = E(-D) \subset E$ is $\mathrm{id}_E \otimes j$, so
		\begin{align}\label{e111}
			F_{\ell+1}(E\vert{}_Y) = \operatorname{Im}\bigl(\mathrm{id}_{E\vert{}_Y} \otimes j\vert{}_Y \colon E\vert{}_Y \otimes_{\mathcal{O}_Y} \mathcal{O}_X(-D)\vert{}_Y \to E\vert{}_Y\bigr)\,.
		\end{align}
		On $U$ as above, $\mathcal{O}_X(-D)\vert{}_U = f\,\mathcal{O}_U$ is free with generator $f$. Hence on $Y \cap U$, the map $j\vert{}_Y \colon \mathcal{O}_X(-D)\vert{}_Y \to \mathcal{O}_Y$ has image $f\vert{}_Y \cdot \mathcal{O}_{Y\cap U}$, which is the ideal sheaf $\mathcal{I}_H$ of $H = Y \cap D$ in $Y\cap U$. Therefore
		$$\mathcal{O}_X(-D)\vert{}_Y \cong \mathcal{I}_H = \mathcal{O}_Y(-H)\,.$$
		Since $E\vert{}_Y$ is locally free, it follows from \eqref{e111} that $F_{\ell+1}(E\vert{}_Y) = \mathcal{I}_H \cdot E\vert{}_Y = E\vert{}_Y(-H)$.
		\smallskip
		
		\noindent
		\textit{Proof of (3).} By \eqref{3} and \eqref{eq:restr-ses}, $F_i(E\vert{}_Y) / F_{i+1}(E\vert{}_Y) \cong W_i\vert{}_Y$. Since $W_i$ is an $\mathcal{O}_D$-module,
		$$W_i\vert{}_Y = W_i \otimes_{\mathcal{O}_X} \mathcal{O}_Y \cong W_i \otimes_{\mathcal{O}_D} \bigl(\mathcal{O}_D \otimes_{\mathcal{O}_X} \mathcal{O}_Y\bigr) \cong W_i \otimes_{\mathcal{O}_D} \mathcal{O}_H\,,$$
		because $\mathcal{O}_D \otimes_{\mathcal{O}_X} \mathcal{O}_Y = \mathcal{O}_X/(\mathcal{I}_D + \mathcal{I}_Y) = \mathcal{O}_H$. As $W_i$ is a locally free $\mathcal{O}_D$-module, $W_i \otimes_{\mathcal{O}_D} \mathcal{O}_H$ is a locally free $\mathcal{O}_H$-module, of the same local rank as $W_i$ at each point of $H$. This completes the proof.
	\end{proof}
	Thus, for a general hypersurface $X_n$ satisfying conditions \eqref{f1} and \eqref{f2}, consider the following subsheaves of $E\big|_n$ defined by
	{\small	$$F_i(E\big|_n):= \Im \bigl((F_iE)\big|_{X_n} \to E\big|_n\bigr)\,,\,1\leq i\leq \ell+1\,.$$}
	It follows from the above Lemma that $E\big|_n$ gets an induced parabolic structure of length $\ell$ over $D_n$ via
	{\small	\begin{align}\label{restricted filtration}
			E\big|_n = F_1(E\big|_n)\supset F_2(E\big|_n)\supset\cdots\supset F_{\ell}(E\big|_n)\supset F_{\ell+1}(E\big|_n) \cong E\big|_n(-D_n)
	\end{align}}
	and with the same weights $\alpha_i$ as $E_*$.
	We shall denote this resulting parabolic bundle on $X_n$ by $E_*\big|_n$\,. 
	
	\medskip	
	\subsection{Restriction of parabolic Lie algebroid connections}\hfill\\  \label{restriction}
	
	Let $(V,\phi)$ be a Lie algebroid on $X$ such that the anchor map $\phi: V \to T_X$ factors through $T_X(-\log D)\subset T_X$. Assume that $L$ be a very ample divisor on $X$, and $X_n \in |L^{\otimes n}|$ be a general hypersurface such that $X_n$ intersects each component of $D$ transversely. Thus, $D_n:=D \cap X_n$ is also a strict normal crossing divisor. Define $$V\big|_n := V\big|_{X_n}\,.$$ Let $N_{X_n/X}:=\mc{O}(X_n)|_{X_n}$ denote the normal bundle of the hypersurface $X_n$ in $X$. Consider the logarithmic normal bundle sequence \cite[\S 7.4, p. 212]{GKK10}
	\[0\longrightarrow T_{X_n}(-\log D_n)\longrightarrow T_X(-\log D)|_{X_n} \longrightarrow N_{X_n/X}\longrightarrow 0\]
	Let $\psi: V\big|_n \longrightarrow N_{X_n/X}$ denote the composition 
	$$V\big|_n \xrightarrow{\,\,\phi|_{X_n}\,\,} T_X(-\log D)\big|_{X_n}\xtwoheadrightarrow{\,\,\,\,} N_{X_n/X}\,.$$
	Let $$V_n := \ker(\psi)= (\phi|_{X_n})^{-1}\bigl(T_{X_n}(-\log D_n)\bigr)\,.$$ 
	Assume that $\psi$ is surjective. Then 
	$V_n$ is a vector subbundle of $V\big|_n$ due to $N_{X_n/X}$ being locally free. Let $\phi_n$ denote the restriction of $\phi\big|_{X_n}$ to $V_n$. We get the following diagram with horizontal row exact:
	{\small \[
		\xymatrix@C=3.5em{
			0 \ar[r] & V_n \ar[r] \ar[rd]_{\phi_n}& V|_{n} \ar[r]^(.46){\phi|_{X_n}}
			\ar@/^1.5pc/[rr]^{\psi}
			&
			T_X(-\log D)|_{X_n}
			\ar[r]
			&
			N_{X_n/X} \ar[r]& 0\\
			&& T_{X_n}(-\log D_n) \ar@{^{(}->}[ru] & & &
		}
		\]}
	Following arguments in \cite{BS26}, the pair $(V_n,\phi_n)$ gives rise to a Lie algebroid on $X_n$. \\
	\noindent
	
	Let $\nabla_* : E_*\longrightarrow E_*\otimes V^*$
	be a parabolic $(V,\phi)$--connection on $E_*$. By Lemma \ref{lem:restriction}, $E_*\big|_n$ is a parabolic bundle on $X_n$ with a parabolic structure over $D_n$ and whose weights are same as those of $E_*$.  
	
	\begin{proposition}\label{prop:restriction of connection}
		Let $\psi: V|_n \longrightarrow N_{X_n/X}$ be surjective; this holds, for example, when $\phi|_{X_n}$ is surjective. Then $\nabla_*$ restricts to a parabolic $(V_n,\phi_n)$--connection on $E_*\big|_n$.
	\end{proposition}
	\begin{proof}
		Consider the following diagram with exact rows, where the bottom row is exact due to surjectivity of $\psi$:
		{\Small \begin{align}\label{dd}
				\xymatrix{
					0 \ar[r] & N^*_{X_n/X} \ar[r] \ar[d]^{\mathrm{Id}} & \Omega^1_X\big|_n \ar[r] \ar[d]^{\phi|^*_{X_n}} & \Omega^1_{X_n} \ar[r] \ar[d]^{\phi^*_n} \ar[r] & 0 \\
					0 \ar[r] & N^*_{X_n/X} \ar[r]^{\psi^*}  & \bigl(V\big|_n\bigr)^* \ar[r] & V_n^* \ar[r] & 0
				}
		\end{align}}
		Let $\pi_n:V^*|_{X_n}\longrightarrow V_n^*$ be the quotient map. For a local section $\bar s$ of $E|_{X_n}$, choose a local lift $s$ to $E$ and define
		\[
		\nabla_n(\bar s)=(\operatorname{id}\otimes\pi_n)(\nabla s|_{X_n}).
		\]
		If $t$ is a local equation of $X_n$, then
		\[
		\nabla(ts)=t\nabla s+s\otimes\phi^*(dt).
		\]
		The first term vanishes after restriction, while
		\[
		\pi_n\bigl(\phi^*(dt)|_{X_n}\bigr)=0
		\]
		because this element comes from $N^*_{X_n/X}$. Thus the definition is independent of the lift. The Leibniz rule and preservation of the restricted filtrations follow from those of $\nabla$.
		
		\medskip
		\noindent
		Recall our notation $Q=\coker(\phi^*)$. Analogously, denote $Q_n := \coker(\phi^*_n)$. Define $Q\big|_n := Q\big|_{X_n}$.
		It follows from diagram \ref{dd} that $Q\big|_n\cong \coker(\phi\big|_{X_n}^*)$. Applying Snake lemma to the diagram \ref{dd}, one thus obtains
		\begin{align}\label{Q_n-iso}
			\varphi_n:Q\big|_n \xrightarrow{\simeq} Q_n\,.
		\end{align}
		Restricting to $D_{n,j} = D_j\cap X_n$ for each $j=1,\cdots,r$ and going modulo torsion subsheaf (see \S~\ref{subsection:torsion-sheaf}), $\varphi_n$ gives rise to an isomorphism 
		{\small 
			\begin{align}\label{e12}
				\frac{\bigl(Q\big|_n\bigr)\big|_{D_{n,j}}}{\Tor\bigl(\bigl(Q\big|_n\bigr)\big|_{D_{n,j}}\bigr)}\xrightarrow{\,\,\,\,\,\simeq\,\,\,\,\,\,} \frac{Q_n\big|_{D_{n,j}}}{\Tor\bigl(Q_n\big|_{D_{n,j}}\bigr)}=: Q_{n,j}\,.
		\end{align}}
		Applying Lemma \ref{lem:torsion-free-quotient-restricts} for $(Y,Y_j)=(X_n,D_{n,j})$, we get 
		{\small $$\frac{\bigl(Q\big|_n\bigr)\big|_{D_{n,j}}}{\Tor\bigl(\bigl(Q\big|_n\bigr)\big|_{D_{n,j}}\bigr)} \cong \Bigl(\frac{Q|_{D_j}}{\Tor(Q|_{D_j})}\Bigr)\Big|_{D_{n,j}} = Q_j|_{D_{n,j}}\,.$$}
		It follows from \eqref{e12} that we have an isomorphism
		{\Small\begin{align}\label{e13}
				\varphi_{n,j}:Q_j\big|_{D_{n,j}}\xrightarrow{\,\,\,\,\,\simeq\,\,\,\,\,\,}  Q_{n,j}\,.
			\end{align}
		}
		Recall the maps $\rho^V_j : \mc{O}_{D_j}\to Q_j$ from \eqref{eqn:rho-map}, and define $\rho^{V_n}_j: \mc{O}_{D_{n,j}}\to Q_{n,j}$ for the Lie algebroid $(V_n,\phi_n)$ on $X_n$ in a similar manner. One has the following commutative diagram:
		{\Small \begin{align}\label{d1}
				\xymatrix{& \mc{O}_{D_{n,j}} \ar[ld]_{\rho^{V}_j|_{D_{n,j}}} \ar[rd]^{\rho^{V_n}_j} &\\
					Q_j\big|_{_{D_{n,j}}} \ar[rr]_{\simeq}^{\varphi_{n,j}} && Q_{n,j} 
				}
		\end{align}}
		Recall that $\text{Gr}^j_i(E):= \Bigl(\frac{F_iE}{F_{i+1}E}\Bigr)\Big|_{D_j}$, and analogously define
		{\small \begin{align}\label{g}
				\text{Gr}^j_i(E\big|_n):= \Bigl(\dfrac{F_i(E|_n)}{F_{i+1}(E|_n)}\Bigr)\Big|_{D_{n,j}}\,\,\,\, \text{for each}\,\,\,\, i=1,\cdots,\ell\,\,\, \text{and}\,\,\, j=1,\cdots,r\,.
		\end{align}}
		It follows from the proof of Lemma \ref{lem:restriction} that $\text{Gr}^j_i(E|_n)\cong \text{Gr}^j_i(E)\big|_{D_{n,j}}\,\,,$
		such that the following diagram commutes:
		{\Small \begin{align}\label{d2}
				\xymatrix{\text{Gr}^j_i(E|_n) \ar[rrr]^{\text{Res}^j_i(\nabla_n)} \ar[d]_{\cong} &&& \text{Gr}^j_i(E|_n)\otimes Q_{n,j} \ar[d]^{\cong} \\
					\text{Gr}^j_i(E)\big|_{D_{n,j}} \ar[rrr]^{\text{Res}^j_i(\nabla)\big|_{D_{n,j}}}
					&&& \text{Gr}^j_i(E)\big|_{D_{n,j}}\otimes Q_j|_{D_{n,j}}
				}
		\end{align}}
		Now, the parabolic $(V,\phi)$-connection $\nabla$ satisfies $\Res_i^j(\nabla)\,=\, \alpha_i\, \id_{\text{Gr}_i^jE} \otimes \rho_j^V(1)$; see Definition \ref{def:quasi-parabolic-lie-algebroid-connection}. It follows immediately from the diagrams \ref{d1} and \ref{d2} that the residue maps $\mathrm{Res}^j_i(\nabla_n)$ of \eqref{eqn:residue} coincide with $\alpha_i\id_{\text{Gr}_{j}^{i}(E|_n)}\otimes \rho^{V_n}_j(1)$, where $\text{Gr}^j_i(E|_n)$ is as in \eqref{g}. 
		Thus, 
		$\nabla_n : E\big|_n\longrightarrow E\big|_n\otimes V_n^*
		$
		induces a parabolic $(V_n,\phi_n)$--connection on $E_*\big|_n$.
	\end{proof}
	
	\begin{theorem} \label{restrictionthm}
		Let $X$ be a smooth irreducible projective variety of dimension at least three, and let $L$ be a very ample line bundle on $X$. Suppose that the anchor of $(V,\phi)$ factors through a surjection
		\[
		V\twoheadrightarrow T_X(-\log D).
		\]
		Let $E_*$ be a parabolic vector bundle on $X$. For every sufficiently large $n$ and a general smooth hypersurface $X_n\in|L^{\otimes n}|$, restriction induces a bijection between the parabolic $(V,\phi)$-connections on $E_*$ and the parabolic $(V_n,\phi_n)$-connections on $E_*|_{X_n}$.
		
		In particular, $E_*$ admits a parabolic $(V,\phi)$--connection if and only if $E_*|_{X_n}$ admits a parabolic $(V_n,\phi_n)$--connection.
	\end{theorem}
	Let $\mathcal{C}_{E_*, V}$ denote the sheaf of generalized parabolic $(V,\phi)$--connections on $E_*$. Then by Proposition \ref{prop:parabolic-atiyah}, $\mathcal{C}_{E_*, V}$ fits into the Atiyah short exact sequence :
	$$ 0 \longrightarrow \mathcal{F}_{E_*} \longrightarrow \mathcal{C}_{E_*, V} \longrightarrow \mathcal{O}_X \longrightarrow 0\, .$$ 
	Denote $\mathcal P_{E_*}:=\mc{P}ar\mc{E}nd(E_*)$. Recall that $\mc F_{E_*}$ is the kernel of the following map
	{\small \[
		\delta_X:\mc{P}_{E_*} \otimes V^*\longrightarrow	\mathcal R_{E_*}:=
		\bigoplus_{j,i}
		\mathcal Hom_{\mathcal O_{D_j}}
		\bigl(\text{Gr}^j_iE, \text{Gr}^j_iE\otimes Q_{j}\bigr).
		\]}
	Define $\mathcal R_n:=\mc R_{(E_*|_n)}$ and $\mathcal P_n:=\mc{P}ar\mc{E}nd(E_* \vert_{n})$. Similarly consider the natural map
	\[
	\delta_n:\mathcal P_n\otimes V_n^*\longrightarrow\mathcal R_n.
	\]
	Let $\mathcal F_n=\ker\delta_n$.
	
	\begin{proposition}
		There exists a natural map $\Phi:\mathcal F_{E_*}\big|_{X_n}\longrightarrow\mathcal F_n$ with $\ker\Phi=\mathcal P_n\otimes N_{X_n/X}^*$. Consequently, there exists the following \ses:
		\begin{equation}  \label{e32}
			0\longrightarrow\mathcal P_n\otimes N^*_{X_n/X}
			\longrightarrow\mathcal F_{E_*}\big|_{X_n} \longrightarrow\mathcal F_n \longrightarrow 0.
		\end{equation}
	\end{proposition}
	
	\begin{proof}
		Choose $X_n \in |L^{\otimes n}|$ so that it avoids the finitely many associated points of the sheaves $\im \delta_X$ and $\coker \delta_X$.
		It follows from Lemma \ref{lem:regular-divisor} that the short exact sequences
		\[
		0\longrightarrow\mathcal F_{E_*}
		\longrightarrow\mathcal P_{E_*} \otimes V^*
		\longrightarrow \im \delta_X
		\longrightarrow0
		\]
		and
		\[
		0\longrightarrow \im \delta_X
		\longrightarrow\mathcal R_{E_*}
		\longrightarrow\mathcal \coker\, \delta_X
		\longrightarrow0\,,
		\]
		after restricting to $X_n$, remain exact, which implies
		\begin{align}\label{e31}
			\mathcal F_{E_*}|_{X_n}=\ker(\delta_X|_{X_n}).
		\end{align}
		Moreover, the compatibilities of the parabolic filtrations under restriction, using the isomorphism $\varphi_{n,j}:Q_j\big|_{D_{n,j}}\xrightarrow{\,\,\,\,\,\simeq\,\,\,\,\,\,}  Q_{n,j}\,$ from \eqref{e13}, and using $\text{Gr}^j_i(E|_n)\cong \text{Gr}^j_i(E)\big|_{D_{n,j}}\,\,,$ stated in the proof of Proposition \ref{prop:restriction of connection} gives
		\[
		\mathcal P_{E_*}\big|_{X_n}\simeq\mathcal P_n,
		\qquad
		\mathcal R_{E_*}\big|_{X_n}\simeq\mathcal R_n.
		\]
		
		\noindent
		The dual normal sequence is
		\[
		0\longrightarrow N^*_{X_n/X} \xrightarrow{\,\,\psi_n^*\,\,}V^*\big|_{X_n} \xrightarrow{\,\,\pi_n\,\,}V_n^* \longrightarrow0.
		\]
		Since $\mathcal P_n\simeq\mathcal P_{E_*}\big|_{X_n}$ is locally free by Proposition \ref{parendfree}, tensoring gives an exact sequence
		\begin{equation} \label{e36}
			0\longrightarrow\mathcal P_n \otimes N^* \longrightarrow\mathcal P_n\otimes V^*|_{X_n} \xrightarrow{\,\,p\,\,} \mathcal P_n\otimes V_n^* \longrightarrow0, \qquad p=\operatorname{id}_{\mathcal P_n}\otimes\pi_n.
		\end{equation}
		The compatibility with the residue of the quotients gives
		\begin{equation} \label{e37}
			\delta_X\big|_{X_n}=\delta_n \circ p.
		\end{equation}
		Indeed, projecting a homomorphism by $\pi_{n}$ and then taking its induced residue on a graded piece is the same as first taking its residue on $X$ and then restricting to $X_n$. This is the compatibility established in subsection \ref{restriction}.

		Combining \eqref{e31} and \eqref{e37}, we obtain
		\begin{equation} \label{e38}
			\mathcal F_{E_*}\big|_{X_n}=\ker(\delta_n \circ p)= p^{-1}(\mathcal F_n).
		\end{equation}
		Thus, restricting $p$ to $\mathcal F_{E_*}\big|_{X_n}$ defines the surjection
		\[
		\Phi:\mathcal F_{E_*}\big|_{X_n}\longrightarrow\mathcal F_n.
		\]
		
		\noindent
		By \eqref{e36}, the kernel of $\Phi$ is given by
		\[
		\ker\Phi=\ker p=\mathcal P_n\otimes N^*.
		\]
		Consequently, we obtain the following short exact sequence :
		\begin{equation}  \label{e32}
			0\longrightarrow\mathcal P_n\otimes N^*_{X_n/X}
			\longrightarrow\mathcal F_{E_*}\big|_{X_n} \longrightarrow\mathcal F_n \longrightarrow 0.
		\end{equation}
	\end{proof}
	
	\begin{proof} [Proof of Theorem \ref{restrictionthm}]
		For a vector bundle $\mathscr G$ on $X$, Serre duality gives
		\[
		H^i(X,\mathscr G\otimes L^{-m})^* \simeq H^{d-i}
		\left(X,\mathscr G^*\otimes K_X\otimes L^m\right),
		\]
		where $d=\dim X\geq3$. Thus, by Serre vanishing,
		\begin{equation} \label{sve1}
			H^i(X,\mathscr G\otimes L^{-m})=0 \qquad
			(m\gg0,\ 0\leq i<d).
		\end{equation}
		We apply this to the fixed vector bundles $\mathcal F_{E_*}$ and $\mathcal P_{E_*}$. Since $d\geq3$, the vanishings needed below hold for all sufficiently large $n$. Taking the \les in cohomology for the restriction sequence
		\[
		0\longrightarrow \mathcal F_{E_*}\otimes L^{-n} \longrightarrow
		\mathcal F_{E_*} \longrightarrow \mathcal F_{E_*}\big|_{X_n} \longrightarrow0,
		\]
		and using \eqref{sve1} for $n\gg0$, we obtain
		\begin{equation} \label{e45}
			H^0(X,\mathcal F_{E_*}) \xrightarrow{\ \sim\ } H^0(X_n,\mathcal F_{E_*}\big|_{X_n}).
		\end{equation}
		and
		\begin{equation} \label{e34}
			H^1(X,\mathcal F_{E_*}) \xrightarrow{\ \sim\ } H^1(X_n,\mathcal F_{E_*}\big|_{X_n}).
		\end{equation}
		
		Since $X_n\in|L^{\otimes n}|$, the conormal bundle is $N_{X_n/X}^*\simeq L^{-n}|_{X_n}$, and we obtain the following \ses
		\[
		0\longrightarrow \mathcal P_{E_*}\otimes L^{-2n} \longrightarrow
		\mathcal P_{E_*}\otimes L^{-n} \longrightarrow \mathcal P_n\otimes N_{X_n/X}^*
		\longrightarrow0.
		\]
		For $i=0,1$, the groups adjacent to $H^i(X_n,\mathcal P_n\otimes N_{X_n/X}^*)$ in the associated long exact cohomology sequence are
		\[
		H^i(X,\mathcal P_{E_*}\otimes L^{-n})
		\quad\text{and}\quad
		H^{i+1}(X,\mathcal P_{E_*}\otimes L^{-2n}).
		\]
		They vanish by \eqref{sve1} for $n>>0$. Therefore
		\begin{equation}
			\label{e33}
			H^0(X_n,\mathcal P_n\otimes N_{X_n/X}^*)=H^1(X_n,\mathcal P_n\otimes N_{X_n/X}^*)=0.
		\end{equation}
		The cohomology sequence associated with \eqref{e32}, together with \eqref{e33} gives
		\begin{equation} \label{e46}
			H^0(X_n,\mathcal F_{E_*}|_{X_n})
			\xrightarrow{\sim}
			H^0(X_n,\mathcal F_n)
		\end{equation}
		and
		\begin{equation}
			\label{e35}
			H^1(X_n,\mathcal F_{E_*}|_{X_n})
			\hookrightarrow
			H^1(X_n,\mathcal F_n).
		\end{equation}
		Combining \eqref{e45} and \eqref{e46}, we obtain
		\begin{equation} \label{e47}
			r_n^0:H^0(X,\mathcal F_{E_*})
			\xrightarrow{\sim}
			H^0(Y,\mathcal F_n).
		\end{equation}
		Similarly combining \eqref{e34} with \eqref{e35} gives the injective homomorphism
		\begin{equation} \label{e39}
			r^1_nY:H^1(X,\mathcal F_{E_*})\xhookrightarrow{\,\,\,\,\,\,\,\,\,} H^1(X_n,\mathcal F_n).
		\end{equation}
		Restricting generalized parabolic connections to $X_n$ and projection by $\pi_n:V^* \big|_{X_n} \longrightarrow V^*_n$
		induces a morphism of the parabolic Atiyah sequences:
		\[\begin{tikzcd}
			0 & {\mathcal F_{E_*}} && {\mathcal C_{E_*, V}} && {\mathcal O_X} & 0 \\
			0 & {\mathcal F_n} && {\mathcal C_{{E_*}\big|_n, V_n}} && {\mathcal O_{X_n}} & 0
			\arrow[from=1-1, to=1-2]
			\arrow[from=1-2, to=1-4]
			\arrow[from=1-2, to=2-2]
			\arrow[from=1-4, to=1-6]
			\arrow[from=1-4, to=2-4]
			\arrow[from=1-6, to=1-7]
			\arrow[from=1-6, to=2-6]
			\arrow[from=2-1, to=2-2]
			\arrow[from=2-2, to=2-4]
			\arrow[from=2-4, to=2-6]
			\arrow[from=2-6, to=2-7]
		\end{tikzcd}\]
		
		Consequently,
		\begin{equation} \label{e38}
			r^1_n\left(\text{at}^{\mathrm{par}}_{V}(E_*)
			\right)=\text{at}^{\mathrm{par}}_{V_n}(E_*\big|_n).
		\end{equation}
		
		Suppose that $E_* \big\vert_n$ admits a parabolic $(V_n,\phi_n)$--connection. Then its Atiyah class $\text{at}^{\mathrm{par}}_{V_n}(E_*\big|_n)=0$. Therefore, by \eqref{e39} and \eqref{e38}, we get $$\text{at}^{\mathrm{par}}_{V}(E_*)=0.$$ 
		Hence $E_*$ admits a parabolic $(V,\phi)$--connection $\nabla_0$.

		The difference $\nabla_n-\nabla_0|_{X_n}$
		is a global section of $\mathcal F_n$. By \eqref{e47}, it has a unique lift
		$\theta\in H^0(X,\mathcal F_{E_*})$. Then
		\[
		\nabla=\nabla_0+\theta
		\]
		is a parabolic connection on $E_*$ whose restriction is $\nabla_n$.
		
		Finally, if two parabolic connections on $E_*$ have the same restriction, their difference is a section of $\mathcal F_{E_*}$ lying in the kernel of $r_n^0$. By \eqref{e47}, this difference is zero. Thus the extension is unique. The converse existence implication follows from Proposition \ref{prop:restriction of connection}.
	\end{proof}

	\subsection*{Acknowledgement} The authors thank Prof. Indranil Biswas for helpful comments. The first-named author is supported by the DST-INSPIRE Faculty Fellowship (Research Grant No.: DST/INSPIRE/04/2024/001521), Ministry of Science and Technology, Government of India. The second-named author is supported by a postdoctoral fellowship from IISER Pune.

\end{document}